\documentclass[11pt,letterpaper]{amsart}

\usepackage[letterpaper,margin=1in]{geometry}
\usepackage{amsmath,amsfonts,amssymb,enumerate}
\usepackage{xcolor,tikz}
\usepackage{mathptmx}
\usepackage[protrusion=false]{microtype}
\usepackage[hidelinks,pdfusetitle]{hyperref}

\newcommand{\ZZ}{{\mathbb Z}}
\newcommand{\RR}{{\mathbb R}}
\newcommand{\ab}{{\mathbf a}}
\newcommand{\tb}{{\mathbf t}}
\newcommand{\xb}{{\mathbf x}}
\def\Mc{{\mathcal M}}
\def\Pc{{\mathcal P}}
\def\Qc{{\mathcal Q}}

\newtheorem{Theorem}{Theorem}[section]
\newtheorem{lemma}[Theorem]{Lemma}
\newtheorem{Proposition}[Theorem]{Proposition}
\newtheorem{Corollary}[Theorem]{Corollary}
\theoremstyle{definition}
\newtheorem{Example}[Theorem]{Example}
\numberwithin{equation}{section}

\title[Kempe Equivalence and Toric Ideals]{Kempe Equivalence on Odd Wheels
and Unbounded Generator Degrees for Toric Ideals
of Matching and Cut Polytopes of Planar Graphs}
\author{Ayana Kuroki and Hidefumi Ohsugi}
\hypersetup{
  pdftitle={Kempe Equivalence on Odd Wheels and Unbounded Generator Degrees for Toric Ideals of Matching and Cut Polytopes of Planar Graphs},
  pdfauthor={Ayana Kuroki and Hidefumi Ohsugi}
}

\address{Ayana Kuroki,
	Department of Mathematical Sciences,
	Graduate School of Science and Technology,
    Kwansei Gakuin University,
	Sanda, Hyogo 669-1330, Japan}
\email{gbg91872@kwansei.ac.jp}

\address{Hidefumi Ohsugi,
	Department of Mathematical Sciences,
	School of Science,
	Kwansei Gakuin University,
	Sanda, Hyogo 669-1330, Japan}
\email{ohsugi@kwansei.ac.jp}


\begin{document}
\pagestyle{plain}
\emergencystretch=2em

\begin{abstract}
We prove that, for every \(k\geq1\), all proper \(k\)-edge-colorings
of a wheel with an odd rim are Kempe equivalent, even with arbitrary
nonnegative edge multiplicities.
Consequently, the toric ideal of the matching polytope of a suspension
\(K_1\vee G\) is generated by quadrics if and only if every connected
component of \(G\) is a path or an odd cycle.
Subdividing each spoke of a wheel once, however, leads to arbitrarily
large generator degrees.
For every rim length \(n\geq3\), the toric ideal of the resulting
matching polytope has an indispensable binomial of degree \(n\).
We use this relation to construct simple \(n\)-regular graphs with
edge chromatic transformation index \(n\).
For \(n\geq5\), we lift this relation to the perfect matching
polytope of a simple plane graph \(H_n\), preserving its degree
and minimality.
Its plane dual \(H_n^*\) is a simple planar graph on \(3n\) vertices
whose cut ideal has a minimal generator in every degree from \(5\)
to \(n\).
This disproves a conjecture of Sturmfels and Sullivant.
The same graph has treewidth five and Markov width at least \(n\),
refuting two conjectures of Develin and Sullivant.
Finally, we establish the unboundedness of Markov degrees for binary
hierarchical models on triangulated \(d\)-spheres for every fixed
\(d\geq2\).
\end{abstract}

\maketitle

\section{Introduction}\label{sec:introduction}

\newcommand{\introrevision}[1]{\textcolor{red}{#1}}

All graphs and multigraphs considered in this paper are finite and loopless.
A \emph{Kempe switching} interchanges two colors on one
component of the subgraph formed by their color classes.
Two proper \(k\)-edge-colorings \(f\) and \(g\) of the same multigraph are
\emph{Kempe equivalent}, written \(f\sim_2 g\), if such switchings
transform \(f\) into \(g\) using the same palette.
For a simple graph \(G\), let \(G^{(e)}_{\mathbf a}\) be
obtained by replacing each edge \(e\) by \(a_e\) parallel copies,
possibly none. We ask for which \(G\) all proper \(k\)-edge-colorings
of \(G^{(e)}_{\mathbf a}\) are Kempe equivalent for every
\(\mathbf a\in\mathbb Z_{\geq0}^{E(G)}\) and every \(k\geq1\).

For bipartite multigraphs, Asratian and Mirumyan~\cite[Theorem~2]{Asratyan1991}
showed that changing at most three color classes per step suffices
to connect any two proper \(k\)-edge-colorings
(see also~\cite{Asratian1998,Asratian2009}).
To allow unused colors in their theorem, adjoin a disjoint \(K_{1,k}\)
colored identically in both colorings and restrict the resulting
sequence to the original graph.
Narboni~\cite[Theorem~7]{Narboni2023} proposed a proof of Kempe
equivalence for all proper \((\chi'(G)+1)\)-edge-colorings of a simple
graph \(G\) with chromatic index \(\chi'(G)\).
For an algebraic approach, see~\cite{OhsugiTsuchiya2024Kempe}.

The \emph{suspension} \(\widehat G=K_1\vee G\) of \(G\) is obtained
by adding a new vertex adjacent to every vertex of \(G\).
A wheel is the suspension of a cycle, and we call it
\emph{odd} when its rim has odd length.
Asratian and Casselgren~\cite[Corollary~4.1 and Example~4.1]{AsratianCasselgren2025}
showed that four color classes per step suffice to connect optimal
edge colorings of simple wheels with at least four rim vertices.
This bound is sharp for the wheel with rim \(C_4\).
The fact that this example has an even rim raises a natural question:
do Kempe switchings alone suffice to connect all optimal edge
colorings of a wheel with an odd rim?
Our first result answers this question affirmatively in a more
general setting, allowing arbitrary edge multiplicities and
dropping the optimality assumption.

\begin{Theorem}\label{thm:odd-wheel-recoloring}
Let \(W\) be an odd wheel. For every edge-multiplicity vector
\(\mathbf a\in\mathbb Z_{\ge0}^{E(W)}\), every positive integer
\(k\), and any two proper \(k\)-edge-colorings \(f\) and \(g\) of
\(W^{(e)}_{\mathbf a}\), one has \(f\sim_2 g\).
\end{Theorem}

In order to prove it,
we first permute the colors so that the two colorings agree
on all spoke copies. We then recolor the rim using an exchange lemma
in which the admissible positions for each color form an interval.

Theorem~\ref{thm:odd-wheel-recoloring} also has an algebraic
interpretation.
Indeed, each color class of a proper \(k\)-edge-coloring of
\(G^{(e)}_{\mathbf a}\) projects to a matching of \(G\).
Thus, such a coloring gives a decomposition of the edge-multiplicity
vector \(\mathbf a\) into a sum of \(k\) incidence vectors of
matchings of \(G\).
A Kempe switching replaces two summands in this decomposition
while preserving their sum.
This observation leads naturally to the \emph{matching polytope}
\(\mathcal M_G\), the convex hull of the incidence vectors of
matchings of \(G\).
The toric ideal \(I_{\mathcal M_G}\) encodes the relations among
such decompositions.
In particular, Mori, Motomura, Ohsugi, and
Tsuchiya~\cite[Theorem~1.3]{MoriMotomuraOhsugiTsuchiya}
proved that \(I_{\mathcal M_G}\) is generated by quadratic binomials
if and only if Kempe equivalence holds for all \(\mathbf a\)
and \(k\) as above.

For the wheel \(W_d\) on \(d\geq4\) vertices,
Mori et al.~\cite[Conjecture~6.7]{MoriMotomuraOhsugiTsuchiya}
conjectured that the largest degree of a minimal generator of
\(I_{\mathcal M_{W_d}}\) is two for even \(d\) and four for odd \(d\).
Theorem~\ref{thm:odd-wheel-recoloring} settles the even-order case.
For Gorensteinness and the integer decomposition property of matching
polytopes of wheels, see~\cite{EisleyMatsushitaVindasMelendez2025}.
For \emph{line-perfect} graphs, those with no odd cycle of
length at least five~\cite{Tro}, Mori et al.~\cite[Theorems~5.4 and~5.7]{MoriMotomuraOhsugiTsuchiya}
proved that \(I_{\mathcal M_G}\) is generated by quadratic binomials precisely
when the line graph \(L(G)\) is perfectly contractile, or equivalently,
when \(G\) contains no odd subdivision of \(K_{2,3}\).
Here \(\mathcal M_G\) is the stable set polytope of \(L(G)\)
(see also~\cite{Bert,MOS,OhsugiShibataTsuchiya2023,OhsugiTsuchiya2023Kempe}).
Odd wheels with at least five rim vertices are not line perfect.
Combining Theorem~\ref{thm:odd-wheel-recoloring} with a block
decomposition gives a characterization for all suspensions.

\begin{Theorem}\label{thm:main}
Let \(G\) be a finite simple graph with at least one vertex.
Then the toric ideal \(I_{\mathcal M_{\widehat G}}\) is generated
by quadratic binomials if and only if every connected component
of \(G\) is either a path or an odd cycle.
Here, an isolated vertex is regarded as a path of length zero.
\end{Theorem}

For a wheel \(W\) with an odd rim, Theorem~\ref{thm:main}
shows that the toric ideal of its matching polytope is generated
by quadratic binomials.
How does the situation change if we subdivide each spoke of \(W\)
just once?

More generally, how large can the degrees of minimal generators
of the toric ideals of matching and perfect matching polytopes be?
Let \(\mathcal P_H\) be the convex hull of the incidence vectors of
perfect matchings of \(H\), when these exist.
Mori et al.~\cite[Conjectures~1.5 and~1.6]{MoriMotomuraOhsugiTsuchiya}
conjectured that \(I_{\mathcal M_G}\) and \(I_{\mathcal P_H}\) are
generated in degrees at most four.
Nikolay Ulyanov~\cite{hanrei1} and Hans Raj Tiwary~\cite{hanrei2}
each communicated a counterexample to both conjectures
(Section~\ref{subsec:counterexamples}).
We rule out any uniform bound, even for \emph{indispensable}
binomials, which occur up to scalar in every minimal binomial
generating set.

\begin{Theorem}\label{thm:unbounded}
For every \(n\geq3\) there is a simple planar graph \(G_n\)
on \(2n+1\) vertices such that \(I_{\mathcal M_{G_n}}\) has an
indispensable binomial of degree \(n\).
There is also a simple graph \(B_n\) on \(2n+2\) vertices such that
\(I_{\mathcal P_{B_n}}\) is generated by a single binomial of
degree \(n\).
\end{Theorem}

We obtain \(G_n\) by subdividing each spoke of the wheel
with rim \(C_n\) once.
Thus, for odd \(n\), subdividing each spoke just once takes us
from a toric ideal generated by quadratic binomials to one with
an indispensable binomial of degree \(n\).
Adding a vertex adjacent precisely to the subdivision vertices
gives \(B_n\).

The \emph{edge chromatic transformation index}
\(\chi'_{\mathrm{trans}}(Y)\) is the least \(r\geq2\) such that any two
optimal edge colorings of \(Y\) with the same palette can be joined
through such colorings by changing at most \(r\) color classes per step.
Asratian and Casselgren~\cite[Problem~1.4]{AsratianCasselgren2025}
asked whether this index is bounded by an absolute constant.
We use \(B_n\) to answer their question in the negative.

\begin{Theorem}\label{thm:transformation-index}
For every \(n\ge3\) there exists a finite simple \(n\)-regular graph
\(X_n\) such that
\[
\chi'_{\mathrm{trans}}(X_n)=\chi'(X_n)=n.
\]
\end{Theorem}

Do the degrees of minimal generators remain unbounded for toric
ideals of perfect matching polytopes of planar graphs?
Neither family in Theorem~\ref{thm:unbounded} answers this question.
The graph \(G_n\) has no perfect matching, and \(B_n\) has
a \(K_{3,n}\) minor.

For \(n\geq5\), we replace each rim vertex of
\(B_n\) and its adjacent subdivision vertex by a quadrilateral.
This lets us place the two vertices of degree \(n\) on opposite sides
of the rim.
We choose the edges in each quadrilateral so that the relation for
\(B_n\) lifts to a relation of the same degree for the resulting
plane graph \(H_n\).

\begin{Theorem}\label{thm:planar-perfect}
For every \(n\geq5\) there is a connected simple plane graph
\(H_n\) on \(4n+2\) vertices such that \(I_{\Pc_{H_n}}\) has a
minimal generator of degree \(n\).
\end{Theorem}

The \emph{cut ideal} of a graph \(G\) is the toric ideal of
its cut polytope, the convex hull of the incidence vectors of its cuts.
For connected \(G\), Engstr\"om~\cite{Engstrom2011} proved that this
ideal is generated by quadratic binomials if and only if \(G\) has no \(K_4\) minor,
as conjectured by Sturmfels and Sullivant~\cite[Conjecture~3.5]{SturmfelsSullivant2008}.
Their next conjecture~\cite[Conjecture~3.6]{SturmfelsSullivant2008}
predicts that the cut ideal is generated in degrees at most four if
and only if \(G\) has no \(K_5\) minor. We disprove this conjecture
even for planar graphs.

The perfect matching polytope of \(H_n\) is unimodularly
equivalent to a face of the cut polytope of its plane dual \(H_n^*\).
Thus the generator of degree $n$ in Theorem~\ref{thm:planar-perfect}
also gives a generator of degree $n$ for the cut ideal of \(H_n^*\).
Shortening the prism in the dual graph gives the smaller
examples.

\begin{Theorem}\label{thm:planar-cuts}
For \(n\geq5\), let \(H_n\) be the plane graph constructed
to prove Theorem~\ref{thm:planar-perfect}.
Then its plane dual \(H_n^*\) is a simple planar graph on
\(3n\) vertices. Its cut ideal has a minimal generator
of degree \(k\) for every \(5\leq k\leq n\).
In particular, the degrees of minimal generators of cut ideals
of planar graphs are unbounded.
\end{Theorem}

For \(n\geq6\), the cographic matroids of \(H_n^*\) refute a
conjecture of R\"omer and Saeedi Madani~\cite{RomerSaeediMadani2024}
on cycle ideals (Corollary~\ref{cor:matroid-cycles}).

For a graph \(G\) without isolated vertices, let \(J_G\) be the toric ideal of the binary graph model of \(G\)
(Section~\ref{subsec:markov-width}). The \emph{Markov width}
\(\mu(G)=\omega(J_G)\) is the largest degree of a minimal homogeneous
generator of \(J_G\) if \(J_G\ne0\), and we set \(\mu(G)=2\) otherwise.
For \(G\) without isolated vertices, Sturmfels and
Sullivant~\cite[Theorem~4.1]{SturmfelsSullivant2008} identified \(J_G\)
with the cut ideal of the suspension \(K_1\vee G\).
Answering a question of Develin and Sullivant~\cite[Problem~2.3]{DevelinSullivant2003},
Kr\'al', Norine, and Pangr\'ac~\cite{KralNorinePangrac2010} proved that
\(\mu(G)\leq4\) if and only if \(G\) has no \(K_4\) minor.
As they observed, this verifies the Sturmfels--Sullivant
conjecture~\cite[Conjecture~3.6]{SturmfelsSullivant2008} for suspensions,
since \(K_1\vee G\) has a \(K_5\) minor if and only if \(G\) has a
\(K_4\) minor.

Develin and Sullivant~\cite[Conjectures~2.4 and~2.5]{DevelinSullivant2003}
conjectured that the Markov width of planar graphs is bounded by
an absolute constant \(C\) and, more strongly, that one can take \(C=6\).
They also conjectured that the Markov width of a graph is determined
by its treewidth.

The planar graphs \(H_n^*\) all have treewidth five, yet their
Markov width grows at least linearly with the number of vertices.
Thus the same family that refutes the conjecture of Sturmfels
and Sullivant also refutes both conjectures of Develin and Sullivant.

\begin{Theorem}\label{thm:markov-width}
For every \(n\geq5\), the graph \(H_n^*\) in
Theorem~\ref{thm:planar-cuts} satisfies
\[
 \operatorname{tw}(H_n^*)=5
 \qquad\text{and}\qquad
 \mu(H_n^*)\geq n.
\]
\end{Theorem}

By triangulating the faces of \(H_n^*\) and taking suspensions,
we disprove a conjecture of Engstr\"om, Kahle, and
Sullivant~\cite[Conjecture~5.6]{EngstromKahleSullivant2014} on binary
hierarchical models of triangulated \(d\)-spheres for every
\(d\geq2\) (Corollary~\ref{cor:triangulated-spheres}).

\medskip

This paper is organized as follows.
Section~\ref{sec:matching_edge-coloring} introduces basic facts on
the relationship between Kempe equivalence and quadratic generation of toric ideals.
In Sections~\ref{sec:reduced-colorings} and~\ref{sec:odd-wheel-recoloring},
we prove Theorem~\ref{thm:odd-wheel-recoloring} for odd wheels.
Section~\ref{sec:characterization} applies this result to suspensions.
In Section~\ref{sec:unbounded}, we use wheels with subdivided spokes
to construct a relation of degree \(n\) and show that the edge chromatic
transformation index is unbounded.
Section~\ref{sec:planar-perfect} lifts the relation to perfect matching
polytopes of planar graphs.
Section~\ref{sec:planar-cuts} develops its applications to cut ideals,
cycle ideals of matroids, and binary hierarchical models.

\subsection*{AI declaration}
ChatGPT (6.3 Astra Pro) suggested an approach to handling forced
rim edges in Theorem~\ref{thm:odd-wheel-recoloring} and the constructions
of \(G_n\), \(B_n\), and \(H_n\) from wheels.
It also assisted with literature searches and manuscript preparation.
The authors critically reviewed and revised the proposed arguments
and independently verified all mathematical arguments and references.

\section{Preliminaries}
\label{sec:matching_edge-coloring}

\subsection{Edge colorings and Kempe equivalence}

Let \(H\) be a loopless multigraph.
A \textit{proper \(k\)-edge-coloring} of \(H\) is a map
\[
f:E(H)\longrightarrow [k]:=\{1,2,\dots,k\}
\]
such that \(f(e)\ne f(e')\) whenever \(e\) and \(e'\) are distinct edges sharing an endpoint. The map \(f\) need not be surjective; in particular, some color classes may be empty.
For a proper \(k\)-edge-coloring \(f\) and a color \(j\in[k]\), let
\[
M^{(e)}(f,j) = \{e\in E(H):f(e)=j\}
\]
denote the \(j\)-th color class of \(f\).
Each color class \(M^{(e)}(f,j)\) is a matching of \(H\).
Let \(f\) and \(g\) be proper \(k\)-edge-colorings of the same multigraph \(H\).
We say that \(f\) and \(g\) \textit{differ on exactly \(m\) colors} if
\[
\left| \left\{ j :  M^{(e)}(f,j)\neq M^{(e)}(g,j) \right\} \right| = m.
\]
Equivalently, there exists a set \(S\subseteq [k]\) with \(|S|=m\) such that
\[
M^{(e)}(f,j)=M^{(e)}(g,j) \qquad \text{for every }j\notin S,
\]
and
\[
M^{(e)}(f,j)\neq M^{(e)}(g,j) \qquad \text{for every }j\in S.
\]
For an integer \(r\geq 1\), we write
\[
f\sim_r g
\]
if there exists a sequence
\[
f=f_0,f_1,\ldots,f_\ell=g
\]
of proper \(k\)-edge-colorings of \(H\) such that, for every \(1\leq i\leq\ell\), the colorings \(f_{i-1}\) and \(f_i\) differ on at most \(r\) colors.
Clearly,
\[
f\sim_r g \quad\Longrightarrow\quad f\sim_{r+1}g.
\]
When \(r=2\), each step changes at most two color classes. We refer to such a step as a \textit{two-colored recoloring}. A Kempe switching interchanges two colors on one
connected component of the subgraph formed by their color classes.
On each such component, the color of a single edge determines the
colors of all the other edges by alternation. Thus a two-colored
recoloring interchanges the colors on a union of components and
can be performed one component at a time. In particular, \(f\sim_2 g\)
if and only if \(f\) and \(g\) are Kempe equivalent.

Let \(G\) be a finite simple graph with $E(G)=\{e_1,\ldots,e_m\}$, and let $\ab=(a_1,\ldots,a_m)\in\ZZ_{\geq 0}^{m}$.
The \textit{edge-replication multigraph} \(G^{(e)}_{\ab}\) is the loopless multigraph obtained from \(G\) by replacing each edge \(e_i\) with \(a_i\) parallel copies.
Thus, the underlying simple graph of \(G^{(e)}_{\ab}\) is the spanning subgraph of \(G\) whose edge set is $\{e_i:a_i>0\}$.

\subsection{Matching polytopes and toric ideals}

Let $\Pc\subset\RR_{\geq 0}^{d}$ be a lattice polytope such that
$\Pc\cap\ZZ^d = \{\ab_1,\ldots,\ab_n\}$,
and let $K[\tb,s] = K[t_1,\ldots,t_d,s]$ be the polynomial ring in \(d+1\) variables over a field \(K\).
For $\ab=(a_1,\ldots,a_d)\in\ZZ_{\geq 0}^{d}$,
we write $\tb^{\ab} = t_1^{a_1}\cdots t_d^{a_d}$.
The \textit{toric ring} of \(\Pc\) is
\[
K[\Pc] = K[\tb^{\ab_1}s,\ldots,\tb^{\ab_n}s] \subset K[\tb,s].
\]
Let $K[\xb]=K[x_1,\ldots,x_n]$ be the polynomial ring over \(K\) with the standard grading \(\deg(x_i)=1\).
The \textit{toric ideal} \(I_{\Pc}\) of \(\Pc\) is the kernel of the surjective homomorphism
\[
\pi_{\Pc}:K[\xb]\longrightarrow K[\Pc]
\]
defined by
\[
\pi_{\Pc}(x_i)=\tb^{\ab_i}s \qquad (1\leq i\leq n).
\]
The ideal \(I_{\Pc}\) is a prime ideal generated by homogeneous binomials.
For background on toric ideals, see Herzog, Hibi, and
Ohsugi~\cite[Chapter~3]{HHObook}.
We say that \(I_{\Pc}\) is \textit{generated by quadratic binomials} if it is generated by homogeneous binomials of degree two. Following the usual convention, we also regard the zero ideal as being generated by quadratic binomials.
For a nonzero homogeneous ideal \(I\), let \(\omega(I)\) denote the maximum degree among the elements of a minimal homogeneous generating set of \(I\).
We set $\omega(\{0\})= 2$.

Let \(G\) be a finite simple graph with $E(G)=\{e_1,\ldots,e_m\}$.
For a matching \(M\) of \(G\), let
\[
\rho(M) = \sum_{e_i\in M}\mathbf{e}_i \in\RR^m,
\]
where \(\mathbf{e}_1,\ldots,\mathbf{e}_m\) are the standard unit vectors of \(\RR^m\). Recall that the matching polytope of \(G\) is
\[
\Mc_G = \operatorname{conv} \{\rho(M):M\text{ is a matching of }G\}.
\]
We denote the associated toric ideal by $I_{\Mc_G}$.

\subsection{The recoloring criterion}

Let \(f\) be a proper \(k\)-edge-coloring of
\(G^{(e)}_{\mathbf a}\). Projecting each color class onto the
underlying edges of \(G\) gives matchings \(M_1,\ldots,M_k\) with
\(\mathbf a=\sum_{j=1}^k\rho(M_j)\). Conversely, every such
decomposition gives a proper coloring by assigning the prescribed
colors bijectively to the copies of each edge.

A two-colored recoloring changes at most two of the matchings
and preserves the sum of the incidence vectors of the two matchings
involved.
The following theorem relates the number of
color classes that may change in one step to the degrees of
generators of \(I_{\Mc_G}\).

\begin{Theorem}[{\cite[Theorem~1.3]{MoriMotomuraOhsugiTsuchiya}}] \label{thm:degree}
Let \(G\) be a finite simple graph with $E(G)=\{e_1,\ldots,e_m\}$, and let \(r\geq 2\).
Then the following conditions are equivalent{\rm :}
\begin{enumerate}[\rm (i)]
\item \(\omega(I_{\Mc_G})\leq r\){\rm ;}
\item for every \(\ab\in\ZZ_{\geq 0}^{m}\), every positive integer \(k\), and any two proper \(k\)-edge-colorings \(f\) and \(g\) of \(G^{(e)}_{\ab}\), one has $f\sim_r g$.
\end{enumerate}
\end{Theorem}

In particular, \(I_{\Mc_G}\) is generated by quadratic binomials if and only if, for every \(\ab\in\ZZ_{\geq 0}^{m}\) and every positive integer \(k\), any two proper \(k\)-edge-colorings of \(G^{(e)}_{\ab}\) are connected by a sequence of two-colored recolorings.

\subsection{Fibers and faces}
The \emph{fiber} of a monomial is the set of all monomials with the
same image under \(\pi_{\Pc}\). A binomial \(U-V\in I_{\Pc}\)
gives a \emph{move} between \(WU\) and \(WV\) for any monomial \(W\).
The moves from a binomial generating set connect each fiber.
Indeed, any sum of monomial multiples of the generators has
coefficient sum zero on each connected component, whereas the
difference of any two monomials in the fiber belongs to \(I_{\Pc}\).
In particular, if a fiber consists of two relatively prime monomials,
their difference is indispensable, since a move of smaller degree
leaves a common factor.

We will use the following consequence of the restriction of toric
ideals to faces.

\begin{lemma}\label{lem:face-generators}
Suppose that a lattice polytope \(\Pc\) is unimodularly
equivalent to a face of a lattice polytope \(\mathcal Q\).
For every \(d\), the number of minimal homogeneous generators of
degree \(d\) of \(I_{\Pc}\) is at most the corresponding number
for \(I_{\mathcal Q}\). Under the induced identification of variables,
every indispensable binomial of \(I_{\Pc}\) remains indispensable in
\(I_{\mathcal Q}\).
\end{lemma}

\begin{proof}
Since an integral affine isomorphism preserves homogeneous
binomial relations, we may identify \(\Pc\) with the given face
of \(\Qc\).
Let \(\mathcal G\) be a minimal binomial generating set of \(I_{\Qc}\).
By the proof of \cite[Lemma~2.2(iv)]{MoriOhsugi},
the binomials in \(\mathcal G\) supported on \(\Pc\) generate \(I_{\Pc}\).
They form a minimal generating set, since any redundancy among
them would contradict the minimality of \(\mathcal G\).
For either ideal \(I\), the number of degree-\(d\) elements
in any minimal homogeneous generating set is
\(\dim_K(I/\mathfrak m I)_d\), where \(\mathfrak m\) is the ideal
generated by the variables in the corresponding polynomial ring.
Both assertions follow.
\end{proof}

\section{Reduced colorings of odd wheels}
\label{sec:reduced-colorings}

Throughout this section and the next, let \(W=\widehat{C}_{2m+1}\) be an odd wheel with hub \(v\), where
\[
C_{2m+1}=x_1x_2\cdots x_{2m+1}x_1.
\]
Write \(a_i=x_ix_{i+1}\) for the rim edges, with indices modulo \(2m+1\). Let \(G\) be an edge-replication multigraph of \(W\), and let \(h\) be a proper \(k\)-edge-coloring of \(G\). As in Section~\ref{sec:matching_edge-coloring}, edge multiplicities are allowed to be zero; thus some parallel classes may be empty. For \(a\in E(W)\), let \(B(a)\) be the parallel class consisting of the copies of \(a\), and let \(\operatorname{Col}_h(a)=\{h(e):e\in B(a)\}\). Since \(h\) is proper, no color occurs twice in the same parallel class.

All spoke copies are incident with the hub \(v\), and hence receive
pairwise distinct colors.
\begin{itemize}
    \item
A color appearing on a spoke is called
a \emph{spoke color}.
\item
A color appearing on no spoke is called a
\emph{free color}.
\end{itemize}
If \(\alpha\) is a spoke color, there is a unique
spoke copy of color \(\alpha\), say over \(vx_i\); in this case we write
\(r(\alpha)=x_i\) and call \(x_i\) the \textit{root} of \(\alpha\).

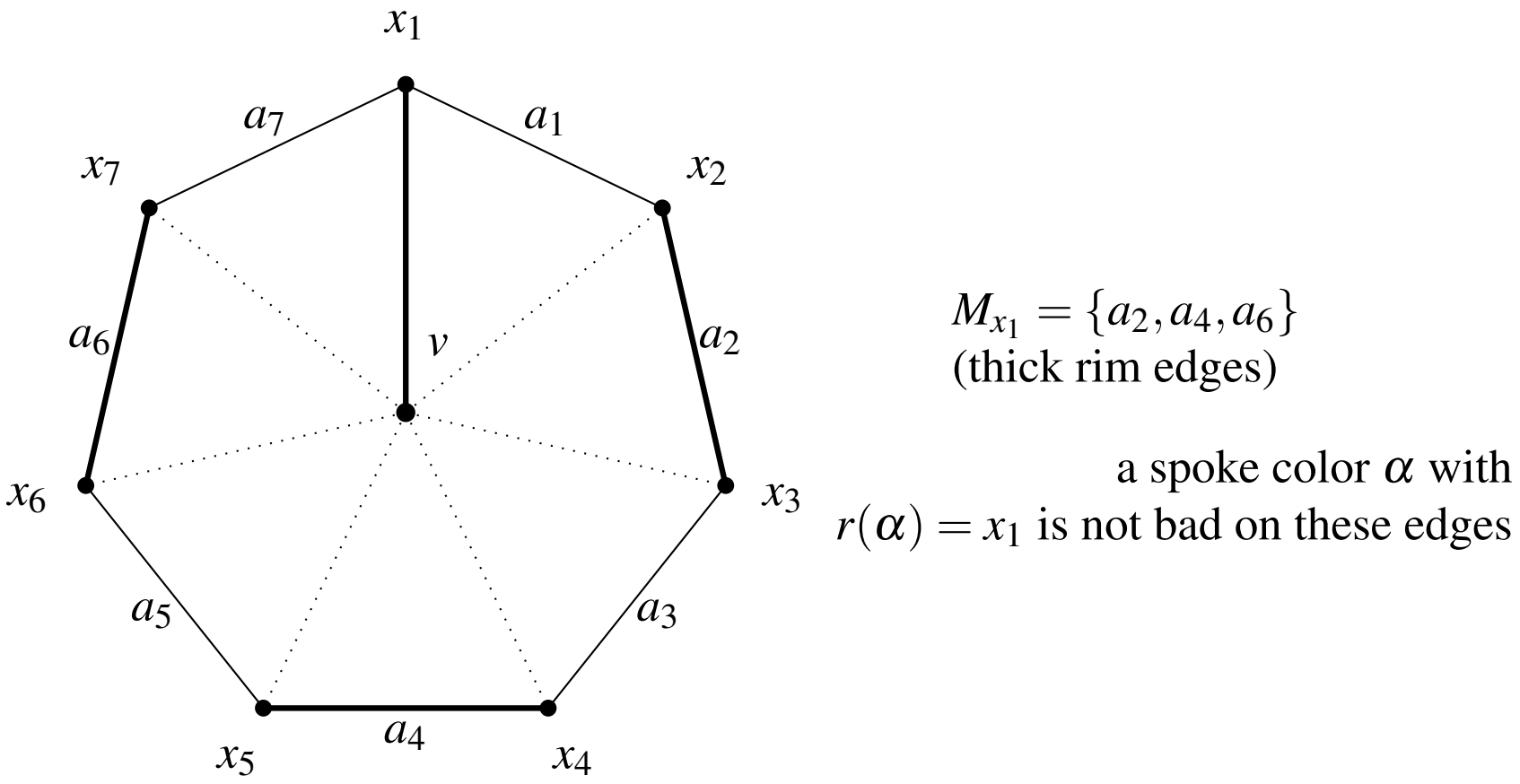
\begin{figure}[htbp]
\centering
\begin{tikzpicture}[scale=1.18, every node/.style={font=\small}]
  \def\R{2.05}
  \foreach \i in {1,...,7} {
    \coordinate (x\i) at ({90-360*(\i-1)/7}:\R);
  }
  \coordinate (v) at (0,0);

  \draw (x1)--(x2)--(x3)--(x4)--(x5)--(x6)--(x7)--cycle;
  \foreach \i in {2,...,7} {\draw[dotted] (v)--(x\i);}
  \draw[very thick] (v)--(x1);

  \draw[very thick] (x2)--(x3);
  \draw[very thick] (x4)--(x5);
  \draw[very thick] (x6)--(x7);

  \foreach \i in {1,...,7} {\fill (x\i) circle (1.5pt);}
  \fill (v) circle (1.7pt);

  \node at (0.20,0.42) {$v$};
  \foreach \i in {1,...,7} {
    \node at ({90-360*(\i-1)/7}:2.42) {$x_{\i}$};
  }

  \node at ({90-360*0.5/7}:2.02) {$a_1$};
  \node at ({90-360*1.5/7}:2.02) {$a_2$};
  \node at ({90-360*2.5/7}:2.02) {$a_3$};
  \node at ({90-360*3.5/7}:2.02) {$a_4$};
  \node at ({90-360*4.5/7}:2.02) {$a_5$};
  \node at ({90-360*5.5/7}:2.02) {$a_6$};
  \node at ({90-360*6.5/7}:2.02) {$a_7$};

  \node[align=left] at (4.5,0.45) {$M_{x_1}=\{a_2,a_4,a_6\}$\\(thick rim edges)};
  \node[align=right] at (4.5,-0.55) {a spoke color $\alpha$ with\\ \qquad $r(\alpha)=x_1$ is not bad on these edges};
\end{tikzpicture}
\caption{The matching \(M_{x_1}\) (thick rim edges) and the rim
edges forbidden or bad for a spoke color rooted at \(x_1\).}
\label{fig:odd-wheel-notation}
\end{figure}

For \(1\le i\le 2m+1\), let \(M_{x_i}\) denote the unique perfect
matching of \(C_{2m+1}-x_i\).  Thus, for example,
\(M_{x_1}=\{a_2, a_4,\ldots,a_{2m}\}\).
A rim edge copy \(e\in B(a)\) colored with a spoke color \(\alpha\) is called
\emph{bad} if \(a\notin M_{r(\alpha)}\).
By properness, a spoke color cannot occur on a rim edge incident with its
root. Figure~\ref{fig:odd-wheel-notation} illustrates this notation for $C_7$.

\subsection{Reduction of bad edges}

We first record the following parity property, which will be used repeatedly below.

\begin{lemma}
\label{lem:matching-parity}
Let \(x_i,x_j\) be distinct vertices of \(C_{2m+1}\), and let \(P\)
be either of the two \(x_i\)--\(x_j\) rim paths.
\begin{enumerate}[{\rm (i)}]
\item If \(|E(P)|\) is odd, then
$
E(P)\cap M_{x_i}=E(P)\cap M_{x_j}.
$
\item If \(|E(P)|\) is even, then
$
E(P)
=
\bigl(E(P)\cap M_{x_i}\bigr)
\sqcup
\bigl(E(P)\cap M_{x_j}\bigr).
$
\end{enumerate}
\end{lemma}

\begin{proof}
Let \(\ell=|E(P)|\).
Write the edges of \(P\), in order from \(x_i\) to \(x_j\), as
\(e_1,e_2,\ldots,e_\ell\).
Since \(e_1\) is incident with \(x_i\), it does not belong to
\(M_{x_i}\).
Thus
\[
 E(P)\cap M_{x_i}=
\begin{cases}
   \{e_2,e_4,\dots,e_{\ell -1}\} & \mbox{if } \ell \mbox{ is odd,}\\
   \{e_2,e_4,\dots,e_{\ell}\} & \mbox{if } \ell \mbox{ is even.}
\end{cases}
\]
Similarly, since \(e_\ell\) is incident with \(x_j\), we have
\[
 E(P)\cap M_{x_j}=
\begin{cases}
   \{e_2,e_4,\dots,e_{\ell -1}\} & \mbox{if } \ell \mbox{ is odd,}\\
   \{e_1,e_3,\dots,e_{\ell-1}\} & \mbox{if } \ell \mbox{ is even.}
\end{cases}
\]
This proves both (i) and (ii).
\end{proof}

For a rim edge \(a\), let \(Q(a)\) be the set consisting of all free
colors together with the spoke colors \(\alpha\) satisfying
\(a\in M_{r(\alpha)}\).

\begin{lemma}
\label{lem:bad-edge-reduction}
Let \(e\in B(a)\) be a bad edge of color \(\alpha\), and suppose
that \(\beta\in Q(a)\) does not belong to
\(\operatorname{Col}_h(a)\).
Then there exists a proper \(k\)-edge-coloring \(h'\) such that
\(h\sim_2 h'\), the colors of all spoke copies are unchanged, and the
number of bad edges strictly decreases.
\end{lemma}

\begin{proof}
If \(m=1\), then no bad rim edge exists, so the assertion is vacuous. Hence assume \(m\ge2\). After a cyclic relabeling, we may assume that \(r(\alpha)=x_1\). Then \(M_{x_1}=\{a_2,a_4,\ldots,a_{2m}\}\). Since \(e\in B(a)\) is bad, \(a\notin M_{x_1}\). Moreover, \(x_1\notin V(a)\) by properness. Hence \(a=a_{2q+1}\) for some \(1\le q\le m-1\). Let \(K\) be the \((\alpha,\beta)\)-colored component containing \(e\), and let \(R\) be the maximal connected segment of \(K\) consisting only of rim copies and containing \(e\). Because \(\beta\notin\operatorname{Col}_h(a)\), the component \(K\) is not an isolated pair of parallel \(\alpha\)- and \(\beta\)-colored copies over \(a\). More generally, no two parallel rim copies in \(K\) can have colors \(\alpha\) and \(\beta\): by properness, such a pair would form an \((\alpha,\beta)\)-colored component by itself. The underlying edges of \(R\) cannot form the entire
rim, since an odd cycle admits no proper two-edge-coloring.
Hence the underlying edges of \(R\) form a rim path.

\medskip

\noindent
{\bf Claim.}
\(R\) does not contain \(x_1\).

Suppose that \(R\) contains \(x_1\), and consider the subsegment of
\(R\) starting at \(e\) and ending when it first reaches \(x_1\).
Since \(e\) lies over \(a_{2q+1}\), this subsegment ends with an edge
lying over \(a_1\) or \(a_{2m+1}\). Along this subsegment, the rim-edge
indices alternate in parity, and the colors alternate between
\(\alpha\) and \(\beta\). Since both \(a_{2q+1}\) and the terminal edge
are odd-indexed, the terminal edge has color \(\alpha\). This
contradicts the \(\alpha\)-colored spoke at \(x_1\). Hence \(R\) does
not contain \(x_1\).

\medskip

Since \(R\) avoids \(x_1\), its underlying edges lie in the path \(C_{2m+1}-x_1\), on which membership in \(M_{x_1}\) alternates from one edge to the next. The colors on \(R\) also alternate between \(\alpha\) and \(\beta\).
Starting from the \(\alpha\)-colored copy \(e\) over \(a\notin M_{x_1}\),
we can follow this alternation in either direction along \(R\).
Hence, for each $e' \in E(R)$ with underlying edge $a' \in E(C_{2m+1})$ we have
\begin{equation}
\label{eq:bad-edge-pattern}
\begin{aligned}
e' \text{ is } \alpha\text{-colored}
&\quad\Longrightarrow\quad a'\notin M_{x_1},\\
e' \text{ is } \beta\text{-colored}
&\quad\Longrightarrow\quad a'\in M_{x_1}.
\end{aligned}
\end{equation}

\medskip

\noindent
{\bf Case 1} (\(\beta\) is free).
Since the only spoke copy of color
\(\alpha\) or \(\beta\) is the \(\alpha\)-colored spoke copy at \(x_1\),
and \(R\) does not contain \(x_1\), the component \(K\) contains no spoke.
Hence \(K=R\). Interchange \(\alpha\) and \(\beta\) on \(K\).
By \eqref{eq:bad-edge-pattern}, every rim edge receiving color
\(\alpha\) after the interchange belongs to \(M_{x_1}\), while
\(\beta\) is free. Thus no new bad edge is created, and \(e\)
ceases to be bad.

\medskip

\noindent
{\bf Case 2} (\(\beta\) is a spoke color).
Let \(r(\beta)=x_j\).
Since \(\beta\in Q(a)\), we have
$
a\in M_{x_j}\setminus M_{x_1}.
$
Let \(P\) be the \(x_1\)--\(x_j\) rim path containing \(a\).
Then $a \in \bigl(E(P)\cap M_{x_j}\bigr)
\setminus
\bigl(E(P)\cap M_{x_1}\bigr)$.
By
Lemma~\ref{lem:matching-parity},
\(P\) has
even length, and
\begin{equation}
\label{eq:two-root-partition}
E(P)=
\bigl(E(P)\cap M_{x_1}\bigr)
\sqcup
\bigl(E(P)\cap M_{x_j}\bigr).
\end{equation}

\medskip

\noindent
{\bf Claim.}
\(R\) does not contain \(x_j\).

Suppose that \(R\) contains \(x_j\), and consider the subsegment of
\(R\) starting at \(e\) and ending when it first reaches \(x_j\). Since \(R\) does not
contain \(x_1\), this subsegment is contained in \(P\). Its terminal
rim edge is incident with \(x_j\), and hence does not belong to
\(M_{x_j}\).
By \eqref{eq:two-root-partition}, it therefore belongs to
\(M_{x_1}\).
By \eqref{eq:bad-edge-pattern}, this edge cannot have
color \(\alpha\), and hence has color \(\beta\). This contradicts the
\(\beta\)-colored spoke at \(x_j\). Thus \(R\) does not contain \(x_j\).

\medskip

Thus \(R\) contains neither \(x_1\) nor \(x_j\). Since \(R\) contains an edge over \(a\in E(P)\), the underlying rim edges of \(R\) form a proper subpath of \(P\).
The only spokes of colors \(\alpha\) and \(\beta\) are incident
with \(x_1\) and \(x_j\), respectively, and hence \(K=R\).

We now interchange \(\alpha\) and \(\beta\) on \(K\). By
\eqref{eq:bad-edge-pattern}, every new \(\alpha\)-colored rim edge
belongs to \(M_{x_1}\). Every new \(\beta\)-colored rim edge is a
former \(\alpha\)-colored edge, so it lies outside \(M_{x_1}\);
since every underlying rim edge of \(K=R\) lies in \(P\), \eqref{eq:two-root-partition} shows that it belongs to \(M_{x_j}\). Hence no new bad edge is created. Moreover,
\(e\) changes from \(\alpha\) to \(\beta\), and
\(a\in M_{x_j}\), so \(e\) is no longer bad.

\medskip

In either case, the interchange on \(K\) is a two-colored
recoloring, leaves all spoke copies unchanged, and strictly
decreases the number of bad edges.
\end{proof}

A proper edge coloring \(h\) is said to be \emph{reduced} if
\(Q(a)\subseteq\operatorname{Col}_h(a)\) whenever \(B(a)\) contains a
bad edge.

\begin{lemma}
\label{lem:reduction}
Every proper \(k\)-edge-coloring \(h\) is \(\sim_2\)-equivalent to a
reduced coloring with the same colors on all spoke copies.
\end{lemma}

\begin{proof}
If \(h\) is not reduced, then some rim parallel class \(B(a)\)
contains a bad edge, and some color
\(\beta\in Q(a)\) is absent from \(B(a)\).
By Lemma~\ref{lem:bad-edge-reduction}, we may decrease the number of
bad edges without changing any spoke color.  Since the number of bad
edges is a nonnegative integer, repeating this process eventually
yields a reduced coloring with the desired properties.
\end{proof}

A rim edge \(a\) is said to be \textit{forced} if \(|B(a)|>|Q(a)|\).
For a reduced coloring \(h\) and a forced rim edge \(a\), define
the \textit{filler set} on \(a\) by
\[
T_h(a)=\operatorname{Col}_h(a)\setminus Q(a).
\]

\begin{lemma}
\label{lem:normal-form}
Let \(h\) be reduced and let $a$ be a rim edge.
\begin{enumerate}[{\rm (1)}]
\item
If \(a\) is not forced, then
$\operatorname{Col}_h(a)\subseteq Q(a)$.

\item
If \(a\) is forced, then
$Q(a)\subsetneq \operatorname{Col}_h(a)$.
Moreover, every color in \(T_h(a)\) is a spoke color \(\alpha\)
satisfying
$a\notin M_{r(\alpha)}$ and $r(\alpha)\notin V(a)$.
\end{enumerate}
\end{lemma}

\begin{proof}
Observe that \(B(a)\) contains a bad edge if and only if \(\operatorname{Col}_h(a)\setminus Q(a)\neq\emptyset\), since every color in this set is necessarily a spoke color that is bad on \(a\).
If \(B(a)\) contains a bad edge $e$,
then we have
\(Q(a)\subseteq\operatorname{Col}_h(a)\)
since $h$ is reduced.
More precisely,
since the color of the bad edge $e$
belongs to
$\operatorname{Col}_h(a)
\setminus Q(a)$, we have
\(Q(a)\subsetneq\operatorname{Col}_h(a)\).

\begin{enumerate}[(1)]
    \item
    Suppose \(|B(a)|\le |Q(a)|\).
If \(B(a)\) contains a bad edge, then \(Q(a)\subsetneq\operatorname{Col}_h(a)\) and hence
\[
|Q(a)| < |\operatorname{Col}_h(a)|=|B(a)|\le |Q(a)|,
\]
a contradiction.
Thus \(B(a)\) contains no bad edge and
\(\operatorname{Col}_h(a)\subseteq Q(a)\).
\item
Suppose \(|B(a)|>|Q(a)|\).  Since all colors in a parallel class are
distinct,
there exists $\alpha\in\operatorname{Col}_h(a)\setminus Q(a)$.
Hence there exists a bad
edge $e \in B(a)$ colored $\alpha$.
Thus
\(Q(a)\subsetneq\operatorname{Col}_h(a)\).

Let $\alpha \in T_h(a)$.
Then $\alpha$ is a spoke color that is bad on \(a\).
In addition,
$\alpha$ cannot be rooted at an endpoint of \(a\) by properness.
Thus $\alpha \in T_h(a)$ satisfies
\(a\notin M_{r(\alpha)}\) and \(r(\alpha)\notin V(a)\).
\qedhere
\end{enumerate}
\end{proof}

\subsection{Forced components and filler sets}

By Lemma~\ref{lem:reduction}, we may work with reduced
colorings.
We now determine how the choice of a filler set
on one forced edge restricts the choices on other forced edges.

\begin{lemma}
\label{lem:forced-matching}
The forced rim edges form a matching in \(C_{2m+1}\).
\end{lemma}

\begin{proof}
Fix \(i\in\mathbb Z/(2m+1)\mathbb Z\), and let
\(p_i=|B(vx_i)|\). Let \(F\) and \(P\) be the numbers of free colors
and spoke colors, respectively, so that \(F+P=k\).

Every free color belongs to both \(Q(a_{i-1})\) and \(Q(a_i)\).
A spoke color rooted at \(x_i\) belongs to neither, while every other
spoke color belongs to exactly one of them. Indeed, if \(r(\alpha)\ne x_i\),
then \(x_i\) is covered by exactly one of \(a_{i-1}\) and \(a_i\) in the
perfect matching \(M_{r(\alpha)}\). Hence
\[
|Q(a_{i-1})|+|Q(a_i)|=2F+P-p_i.
\]
If both \(a_{i-1}\) and \(a_i\) are forced, then
\[
\deg_G(x_i)
>
p_i+|Q(a_{i-1})|+|Q(a_i)|
=
P+2F
\ge
k.
\]
This contradicts the proper \(k\)-edge-coloring \(h\), since all edges
incident with \(x_i\) must receive distinct colors. Therefore no two
forced rim edges are adjacent, and hence the forced rim edges form a
matching in \(C_{2m+1}\).
\end{proof}

Let \(\Gamma\) be the graph with vertex set
\(\{a_1,\ldots,a_{2m+1}\}\) and edge set
\(\{a_i a_{i+2}: i\in\mathbb Z/(2m+1)\mathbb Z\}\).
Then the graph \(\Gamma\) is a cycle of length
\(2m+1\).
We call each connected component of the subgraph of $\Gamma$ induced by the forced rim edges a \textit{forced component}.
By Lemma~\ref{lem:forced-matching},
every forced component is a path.
Fix a forced component and denote its vertices, in order, by
\(e_0,e_1,\ldots,e_t\).
For \(0\le r<t\), let \(b_r\) be
the unique rim edge lying between \(e_r\) and \(e_{r+1}\) in the
original rim cycle.
For \(t\ge 1\), these edges occur consecutively
along the rim in the order
\(
e_0,\, b_0,\, e_1,\, b_1,\, \ldots,\, b_{t-1},\, e_t.
\)

For \(0\le r\le t\), let
\[
C_r=
\{\alpha:\alpha\text{ is a spoke color},\
 e_r\notin M_{r(\alpha)},\ r(\alpha)\notin V(e_r)\}
\]
and let \(d_r=|B(e_r)|-|Q(e_r)|\).  Thus, for a reduced
coloring \(h\), the filler set \(T_h(e_r)\) is a \(d_r\)-subset of
\(C_r\).
Let \(T_r(h)=T_h(e_r)\).

The next lemma contains all the local information about a forced
component that will be used later.
The number \(\lambda_r\) below is the lower bound on
\(\lvert T_r\cap T_{r+1}\rvert\) imposed by the separator \(b_r\).

\begin{lemma}
\label{lem:forced-component-structure}
With the notation above, the following hold.
\begin{enumerate}[{\rm (i)}]
\item
For every spoke color \(\alpha\), the set $\{r:\alpha\in C_r\}$ is an interval in \(\{0,\ldots,t\}\), possibly empty.

\item
For \(0\le r<t\) and every spoke color \(\alpha\),
\[
b_r\in M_{r(\alpha)}
\quad\Longleftrightarrow\quad
\alpha\in C_r\cup C_{r+1}.
\]
Let \(T=(T_0,\ldots,T_t)\) be a sequence with
\(T_i\subseteq C_i\) and \(|T_i|=d_i\), and suppose that the
color set prescribed on \(B(e_i)\) is
\[
Q(e_i)\cup T_i
\qquad (0\le i\le t).
\]
For \(0\le r<t\), let
\[
D_r(T)
=
(C_r\cup C_{r+1})
\setminus
(T_r\cup T_{r+1}).
\]
Then
\[
D_r(T)=Q(b_r)\setminus
\bigl(Q(e_r)\cup T_r\cup Q(e_{r+1})\cup T_{r+1}\bigr).
\]
A coloring of \(B(b_r)\) is proper with respect to
the prescribed colors on the neighboring classes and the fixed
spoke colors, and creates no bad edge, if and only if it assigns
distinct colors from \(D_r(T)\) to the copies in \(B(b_r)\).

\item
With the notation in {\rm (ii)}, the separator classes
\(B(b_0),\ldots,B(b_{t-1})\) can all be colored properly, without
creating bad edges on them, if and only if
\[
|T_r\cap T_{r+1}|\ge\lambda_r
\qquad(0\le r<t),
\]
where
\[
\lambda_r
=
\max\left\{
0,\,
d_r+d_{r+1}+|B(b_r)|-|C_r\cup C_{r+1}|
\right\}.
\]
\end{enumerate}
\end{lemma}

\begin{proof}
Let $\alpha$ be a spoke color.
After a cyclic relabeling, assume that \(r(\alpha)=x_1\).
\begin{enumerate}[(i)]
    \item
Let \(I_\alpha:=\{a\in E(C_{2m+1}):a\notin M_{x_1},\ x_1\notin V(a)\}=\{a_{2j+1}:1\le j\le m-1\}\), which induces a path on \(m-1\) vertices in \(\Gamma\) (and is empty when \(m=1\)). Let \(\mathcal F\) be the fixed forced component, with \(V(\mathcal F)=\{e_0,\ldots,e_t\}\) indexed in order along \(\mathcal F\). By Lemma~\ref{lem:forced-matching}, \(\mathcal F\) has at most \(m\) vertices. Thus \(I_\alpha\cup V(\mathcal F)\) does not cover the \((2m+1)\)-cycle \(\Gamma\). Deleting a vertex outside this union turns \(\Gamma\) into a path containing both \(I_\alpha\) and \(\mathcal F\), so \(I_\alpha\cap V(\mathcal F)\) is an interval in \(\mathcal F\), possibly empty. Since \(\alpha\in C_r\) if and only if \(e_r\in I_\alpha\), the claim follows.

\item
Suppose first that \(\alpha\in C_r\). Then
\(e_r\notin M_{x_1}\) and \(x_1\notin V(e_r)\).
Let \(y\) be the common endpoint of \(e_r\) and \(b_r\).
Since \(y\ne x_1\), the vertex \(y\) is matched in
\(M_{x_1}\). Hence \(b_r\in M_{x_1}\).
The same conclusion holds if \(\alpha\in C_{r+1}\).

Conversely, suppose that \(b_r\in M_{x_1}\).
Then
$e_r,e_{r+1}\notin M_{x_1}$
and \(x_1\notin V(b_r)\).
The root \(x_1\) can therefore
be an outer endpoint of at most one of \(e_r,e_{r+1}\). Hence
$
\alpha\in C_r\cup C_{r+1}.
$
This proves the equivalence.

Every free color lies in both \(Q(e_r)\) and
\(Q(e_{r+1})\). By the equivalence just proved, the spoke colors
in \(Q(b_r)\) are precisely the elements of \(C_r\cup C_{r+1}\).
For each such color \(\alpha\), the matching \(M_{r(\alpha)}\)
contains \(b_r\) and hence contains neither \(e_r\) nor \(e_{r+1}\).
It follows that
\[
Q(b_r)\setminus\bigl(Q(e_r)\cup Q(e_{r+1})\bigr)
=C_r\cup C_{r+1}.
\]
Removing \(T_r\cup T_{r+1}\) gives the asserted
identity. Every color in \(Q(b_r)\) is compatible with the
incident spokes and creates no bad edge on \(B(b_r)\).
The identity therefore gives the stated criterion, including
when \(B(b_r)\) is empty.

\item
Indeed, the edges \(e_0,b_0,e_1,\ldots,b_{t-1},e_t\) form a proper rim path, since \(t+1\le m\) by Lemma~\ref{lem:forced-matching}; hence the separator edges \(b_0,\ldots,b_{t-1}\) are pairwise nonadjacent. Therefore their parallel classes may be colored independently.
By (ii), \(B(b_r)\) can be colored if and only if
$|B(b_r)|\le |D_r(T)|$.
Since \(T_r\subseteq C_r\), \(T_{r+1}\subseteq C_{r+1}\), and
\(|T_i|=d_i\), we have
\[
|D_r(T)|
=
|C_r\cup C_{r+1}|
-|T_r\cup T_{r+1}|
=
|C_r\cup C_{r+1}|
-d_r-d_{r+1}
+|T_r\cap T_{r+1}|.
\]
Therefore
$|B(b_r)|\le |D_r(T)|$
is equivalent to
$
|T_r\cap T_{r+1}|
\ge
d_r+d_{r+1}+|B(b_r)|
-|C_r\cup C_{r+1}|.
$
Since \(|T_r\cap T_{r+1}|\ge0\), this is equivalent to
$
|T_r\cap T_{r+1}|\ge\lambda_r,
$
as desired.\qedhere
\end{enumerate}
\end{proof}

\section{Kempe equivalence on odd wheels}
\label{sec:odd-wheel-recoloring}

We prove Theorem~\ref{thm:odd-wheel-recoloring}
using the structure of reduced colorings established in
Section~\ref{sec:reduced-colorings}.
We first canonicalize the coloring on the forced rim classes and then
canonicalize the spoke colors on the remaining rim classes. After these two steps,
only a free-colored edge-replication multigraph of the rim cycle remains,
which will be handled at the end of the proof.

\subsection{An interval exchange lemma}

By Lemma~\ref{lem:forced-component-structure}, the problem on a forced component reduces to a set-theoretic exchange problem. The crucial point is that the support of each color is an interval.

Let \(C_0,\ldots,C_t\) be finite sets, and fix nonnegative
integers \(d_0,\ldots,d_t\) and
\(\lambda_0,\ldots,\lambda_{t-1}\).
A sequence \((T_0,\ldots,T_t)\) is called \emph{feasible} if
\[
T_i\subseteq C_i,\qquad |T_i|=d_i
\quad (0\le i\le t),
\]
and
\[
|T_i\cap T_{i+1}|\ge\lambda_i
\quad (0\le i<t).
\]
Let \(\mathcal F\) denote the set of all feasible sequences.
Assume \(\mathcal F \ne \emptyset\).
Let \(\mathcal C=\bigcup_{i=0}^t C_i\),
and call its \textit{elements colors}.
For each \(\alpha\in\mathcal C\), define
\begin{align*}
    \operatorname{supp}(\alpha)
&:=\{r:\alpha\in C_r\},\\
q(\alpha)&:=\max({\rm supp}(\alpha)).
\end{align*}
Fix a total order \(\prec\) on the colors such that
\[
q(\beta)>q(\alpha)
\quad\Longrightarrow\quad
\beta\prec\alpha,
\]
with ties broken arbitrarily.
For distinct subsets \(A,B\subseteq C_r\) with
\(|A|=|B|=d_r\), define
\[
A\prec_{\mathrm{lex}} B
\quad\Longleftrightarrow\quad
\min\nolimits_{\prec}(A\mathbin{\triangle}B)\in A.
\]
This is the lexicographic order obtained by listing the
elements of each set in increasing order with respect
to \(\prec\).
We then order feasible sequences lexicographically by
their components.
More precisely, for distinct feasible sequences
\[
T=(T_0,\ldots,T_t),\qquad U=(U_0,\ldots,U_t),
\]
let
\[
r(T,U):=\min\{i:T_i\ne U_i\},
\]
and define
\[
T\triangleleft U
\quad\Longleftrightarrow\quad
T_{r(T,U)}\prec_{\mathrm{lex}}U_{r(T,U)}.
\]
Since the set \(\mathcal F\) is finite
and nonempty, it has a unique minimum:
\[
G=(G_0,\ldots,G_t):=\min\nolimits_{\triangleleft}\mathcal F.
\]

A \emph{block exchange} consists of choosing distinct colors
\(\alpha,\beta\) and indices \(0\le r\le s\le t\) such that
\(\alpha\in T_i\) and \(\beta\notin T_i\) for every
\(r\le i\le s\), and replacing
\[
T_i \quad\text{by}\quad
(T_i\setminus\{\alpha\})\cup\{\beta\}
\qquad (r\le i\le s),
\]
while leaving all other \(T_i\) unchanged.

\begin{lemma}\label{lem:interval-exchange}
Suppose that, for every color \(\alpha\),
the set \(\operatorname{supp}(\alpha)\) is an interval
in \(\{0,\ldots,t\}\).
Then every feasible sequence can be transformed into
\(G\) by a finite sequence of block exchanges
such that every intermediate sequence is feasible.
\end{lemma}

\begin{proof}
We first observe that the total order \(\prec\)
has the following property:
if \(\alpha,\beta\in C_r\) and \(\beta\prec\alpha\), then
\[
\alpha\in C_i
\quad\Longrightarrow\quad
\beta\in C_i
\qquad (i\ge r).
\]
Indeed, both supports contain \(r\), and since they are
intervals and \(q(\beta)\ge q(\alpha)\), the support of
\(\beta\) contains every \(i\) with \(r\le i\le q(\alpha)\).

We show that every feasible sequence can be transformed
into \(G\) by block exchanges that preserve feasibility.
Let \(T=(T_0,\ldots,T_t)\) be feasible, and proceed from
left to right.
Suppose that \(T_i=G_i\) for \(i<r\) and \(T_r\ne G_r\).
By the minimality of \(G\), we have \(G\triangleleft T\).
Since \(r\) is the first index at which they differ, this gives
\[
G_r\prec_{\mathrm{lex}}T_r.
\]
Set
\[
\beta:=\min\nolimits_{\prec}
       (G_r\mathbin{\triangle}T_r).
\]
By the definition of \(\prec_{\mathrm{lex}}\), we obtain
\[
\beta\in G_r\setminus T_r,
\qquad
\beta\prec\alpha
\quad\text{for every }\alpha\in T_r\setminus G_r.
\]

We will replace a suitable color
\(\alpha\in T_r\setminus G_r\) by \(\beta\) simultaneously
in a consecutive block \(T_r,\ldots,T_s\).
The exchange preserves the sizes of all consecutive
intersections inside the block. Only the two boundary inequalities
require separate consideration.

We first choose \(\alpha\in T_r\setminus G_r\) such that,
if \(r>0\),
\[
\left|T_{r-1}\cap
\bigl((T_r\setminus\{\alpha\})\cup\{\beta\}\bigr)\right|
\ge\lambda_{r-1}.
\]
If \(r=0\), there is no left boundary condition, so any
\(\alpha\in T_0\setminus G_0\) may be chosen.
Suppose \(r>0\).
If \(|T_{r-1}\cap T_r|>\lambda_{r-1}\), or if
\(\beta\in T_{r-1}\), then again any
\(\alpha\in T_r\setminus G_r\) satisfies the required condition.

It remains to consider the case
\[
|T_{r-1}\cap T_r|=\lambda_{r-1},
\qquad
\beta\notin T_{r-1}.
\]
We claim that
\[
(T_r\setminus G_r)\setminus T_{r-1}\ne\emptyset.
\]
Suppose otherwise, and set
\[
A=T_r\setminus G_r,\qquad B=G_r\setminus T_r.
\]
Then \(A\subseteq T_{r-1}\), and \(|A|=|B|\) since
\(|T_r|=|G_r|\).
Moreover, \(\beta\in B\setminus T_{r-1}\), so
\[
|B\cap T_{r-1}|
\le |B|-1
=|A|-1.
\]
Consequently,
\[
\begin{aligned}
|G_r\cap T_{r-1}|
&=|T_r\cap T_{r-1}|-|A|+|B\cap T_{r-1}|\\
&\le \lambda_{r-1}-1.
\end{aligned}
\]
Since \(T_{r-1}=G_{r-1}\), this contradicts the feasibility
of \(G\).
We may therefore choose
\[
\alpha\in (T_r\setminus G_r)\setminus T_{r-1}.
\]
For this choice, replacing \(\alpha\) by \(\beta\) in \(T_r\)
leaves its overlap with \(T_{r-1}\) unchanged.

Set
\[
\widetilde T_r:=(T_r\setminus\{\alpha\})\cup\{\beta\}.
\]
By the choice of \(\alpha\), we have
\[
|T_{r-1}\cap\widetilde T_r|\ge\lambda_{r-1}
\qquad\text{if }r>0.
\]
However, if \(r<t\) and
\[
|T_r\cap T_{r+1}|=\lambda_r,\qquad
\alpha\in T_{r+1},\qquad
\beta\notin T_{r+1},
\]
then
\[
|\widetilde T_r\cap T_{r+1}|=\lambda_r-1.
\]
Replacing \(\alpha\) by \(\beta\) in \(T_{r+1}\)
as well restores the original intersection size, since
\[
\left|
\widetilde T_r\cap
\bigl((T_{r+1}\setminus\{\alpha\})\cup\{\beta\}\bigr)
\right|
=
|T_r\cap T_{r+1}|.
\]
This motivates performing the replacement simultaneously
on a consecutive block \(T_r,\ldots,T_s\).
Let \(s\in\{r,\ldots,t\}\) be maximal such that
\[
\alpha\in T_i,\qquad \beta\notin T_i
\quad\text{for every }r\le i\le s.
\]
We now perform the block exchange, setting
\[
T_i'=
\begin{cases}
(T_i\setminus\{\alpha\})\cup\{\beta\},
  & r\le i\le s,\\
T_i, & \text{otherwise}.
\end{cases}
\]

We show that the resulting sequence
\(T'=(T_0',\ldots,T_t')\) is feasible.
First, \(\alpha,\beta\in C_r\), \(\beta\prec\alpha\), and
\(\alpha\in T_i\subseteq C_i\) for \(r\le i\le s\).
Hence the property of the color order gives \(\beta\in C_i\)
for every \(r\le i\le s\).
Thus \(T_i'\subseteq C_i\) and \(|T_i'|=d_i\) for every \(i\).

For \(r\le i<s\), the exchange replaces \(\alpha\)
by \(\beta\) in \(T_i\cap T_{i+1}\). Hence
\[
|T_i'\cap T_{i+1}'|
=
|T_i\cap T_{i+1}|
\qquad (r\le i<s).
\]
The overlap constraint at the left boundary is preserved
by the choice of \(\alpha\).
At the right boundary, if \(s<t\), maximality of \(s\)
implies that either \(\alpha\notin T_{s+1}\) or
\(\beta\in T_{s+1}\).
Therefore,
\[
|T_s'\cap T_{s+1}|
\ge |T_s\cap T_{s+1}|
\ge \lambda_s.
\]
All other overlaps are unchanged.
Hence \(T'\) is feasible.

Finally, the exchange inserts
\(\beta\in G_r\setminus T_r\) and removes
\(\alpha\in T_r\setminus G_r\), so
\[
|T_r'\mathbin{\triangle}G_r|
=
|T_r\mathbin{\triangle}G_r|-2.
\]
Replacing \(T\) by \(T'\) and repeating the construction
eventually gives \(T_r=G_r\), without changing
\(T_0,\ldots,T_{r-1}\).
We then proceed to the next index.
Thus every feasible sequence can be transformed into \(G\).
\end{proof}

\subsection{Realizing block exchanges by recolorings}

Fix the spoke colors of a
proper \(k\)-edge-coloring. By Lemma~\ref{lem:reduction}, there
exists a reduced coloring \(h\) with these spoke colors.
Fix a forced component \(e_0,\ldots,e_t\) with the associated
sets \(C_i\), integers \(d_i\), and bounds \(\lambda_i\).
Each separator \(b_i\) is non-forced by
Lemma~\ref{lem:forced-matching}.
Thus Lemma~\ref{lem:normal-form} implies that no bad edge
occurs on \(B(b_i)\).
Hence Lemma~\ref{lem:forced-component-structure} (iii),
together with \(T_i(h)\subseteq C_i\) and
\(|T_i(h)|=d_i\), shows that
\(T(h):=(T_0(h),\ldots,T_t(h))\) is feasible.
In particular, \(\mathcal F\) is nonempty.
Fix a color order as in the preceding subsection and let
\(G=(G_0,\ldots,G_t)\) be the least feasible sequence.
Our goal is to realize \(G\) without changing the colors on the
spokes or on any other forced component.

\begin{Proposition}
\label{prop:forced-canonicalization}
Let \(h\) be a reduced coloring that agrees with
the prescribed coloring on all spoke copies. 
Then there exists a reduced coloring \(h'\) such that
\[
h\sim_2 h',
\qquad
T_r(h')=G_r \quad (0\le r\le t),
\]
and \(h'\) agrees with \(h\) on all spoke copies and on
\(B(a)\) for every forced rim edge
\(a\notin\{e_0,\ldots,e_t\}\).
\end{Proposition}

\begin{proof}
By Lemma~\ref{lem:forced-component-structure} (i),
each color has interval support. By Lemma~\ref{lem:interval-exchange}, there exists
a sequence of feasible sequences
\[
T(h)=T^{(0)},T^{(1)},\ldots,T^{(N)}=G
\]
such that each step is a block exchange constructed
in the proof of that lemma.
We realize each block exchange by an optional preliminary
recoloring \(\mathcal R_{\mathrm{pre}}\), followed by
a recoloring \(\mathcal R_{\mathrm{block}}\) that interchanges
two colors on a suitable union of two-colored components.
Each operation preserves reducedness and leaves all spoke
copies and all forced rim classes outside the fixed
component unchanged.

Let \(\widetilde h\) be the current reduced coloring,
and write \(T_i=T_i(\widetilde h)\).
Consider one such block exchange \(T\mapsto T'\):
\[
T_i'=
\begin{cases}
(T_i\setminus\{\alpha\})\cup\{\beta\},
    & r\le i\le s,\\
T_i, & \text{otherwise}.
\end{cases}
\]
Here \(\alpha\in T_i\) and
\(\beta\in C_i\setminus T_i\) for \(r\le i\le s\),
\(T'\) is feasible, and \(s\) is maximal such that
\(\alpha\in T_i\) and \(\beta\notin T_i\)
for every \(r\le i\le s\).

We first consider the case
\[
r>0,\qquad
\alpha\in T_{r-1},\qquad
\beta\in\operatorname{Col}_{\widetilde h}(b_{r-1}).
\]
The \(\beta\)-colored copy on \(B(b_{r-1})\)
connects the \(\alpha\)-colored copies on \(B(e_{r-1})\)
and \(B(e_r)\) in the \((\alpha,\beta)\)-colored subgraph.
Since \(T_{r-1}'=T_{r-1}\), the color \(\alpha\)
must remain on \(B(e_{r-1})\).
We therefore seek an available color
\(\gamma\notin\{\alpha,\beta\}\) for a preliminary
recoloring
\[
\beta\mapsto\gamma
\quad\text{on the \(\beta\)-colored copy in \(B(b_{r-1})\)}.
\]
This removes the connection to \(B(e_{r-1})\)
before the \((\alpha,\beta)\)-exchange.
Properness gives \(\beta\notin T_{r-1}\), and hence
\[
D_{r-1}(T')=D_{r-1}(T)\setminus\{\beta\},
\qquad
|D_{r-1}(T')|
\ge |B(b_{r-1})|
=|\operatorname{Col}_{\widetilde h}(b_{r-1})|.
\]
Here the inequality follows from the feasibility
of \(T'\) and
Lemma~\ref{lem:forced-component-structure} (iii),
and the last equality follows from properness.
Since \(\beta\) occurs on \(B(b_{r-1})\) but does not
belong to \(D_{r-1}(T')\), this cardinality inequality
implies that
\[
D_{r-1}(T')\setminus
\operatorname{Col}_{\widetilde h}(b_{r-1})
\ne\emptyset.
\]
Indeed, otherwise
\(D_{r-1}(T')\subseteq
\operatorname{Col}_{\widetilde h}(b_{r-1})\).
This inclusion would be strict, since \(\beta\)
belongs to the latter set but not to the former,
contradicting the cardinality inequality above.
Choose \(\gamma\in D_{r-1}(T')\setminus
\operatorname{Col}_{\widetilde h}(b_{r-1})\).
Then \(\gamma\notin\{\alpha,\beta\}\):
the color \(\alpha\) is excluded from \(D_{r-1}(T')\)
by \(\alpha\in T_{r-1}\), and \(\beta\) is excluded
by \(D_{r-1}(T')=D_{r-1}(T)\setminus\{\beta\}\).
Define \(\mathcal R_{\mathrm{pre}}\) to recolor
the unique \(\beta\)-colored copy in \(B(b_{r-1})\)
with \(\gamma\).
Since \(D_{r-1}(T')\subseteq D_{r-1}(T)\),
Lemma~\ref{lem:forced-component-structure} (ii)
guarantees that this recoloring is proper and
creates no bad edge.
Thus \(\mathcal R_{\mathrm{pre}}\) is a
\((\beta,\gamma)\)-recoloring that changes only this
single copy, preserves reducedness, and changes
no filler set.

After applying \(\mathcal R_{\mathrm{pre}}\) when needed,
continue to denote the coloring by \(\widetilde h\).
We now have
\[
r>0 \text{ and } \alpha\in T_{r-1}
\quad\Longrightarrow\quad
\beta\notin\operatorname{Col}_{\widetilde h}(b_{r-1}).
\]
Let \(K\) be the union of the connected components
of the \((\alpha,\beta)\)-colored subgraph that contain
an \(\alpha\)-colored copy in one of
\(B(e_r),\ldots,B(e_s)\).

\medskip

\noindent{\bf Claim.}
Every \(\alpha\)-colored copy in \(K\)
lies in \(B(e_i)\) for some \(r\le i\le s\),
and every \(\beta\)-colored copy in \(K\) lies
on a rim class adjacent to at least one of
\(B(e_r),\ldots,B(e_s)\).
(Figure~\ref{fig:block-kempe-components} illustrates
the possible local continuation and the obstructions
at the two block boundaries.)

\medskip

\begin{figure}[htbp]
\centering
\begin{tikzpicture}[
    vertex/.style={circle,fill,inner sep=1.5pt},
    colored edge/.style={very thick},
    boundary/.style={densely dashed},
    every node/.style={font=\small}
]

\begin{scope}[xshift=2.1cm]
  \node at (2.85,1.15) {Local continuation};

  \foreach \x in {0,1.9,3.8,5.7}
    \node[vertex] at (\x,0) {};

  \draw[colored edge] (0,0) -- (5.7,0);

  \node at (0.95,0.5) {\(\widetilde e_i\in B(e_i)\)};
  \node at (2.85,0.5) {\(\widetilde c\in B(c)\)};
  \node at (4.75,0.5) {\(B(a)\)};

  \node at (0.95,-0.4) {\(\alpha\)};
  \node at (2.85,-0.4) {\(\beta\)};
  \node at (4.75,-0.4) {\(\alpha\)};

  \node[align=center,anchor=north] at (2.85,-0.85)
    {\(c\in M_{r(\alpha)}\); any further
     \(\alpha\)-colored copy\\[2pt]
     must lie on a forced rim class \(B(a)\).};
\end{scope}

\begin{scope}[yshift=-3.8cm]
  \node at (2.1,1.5) {Left boundary};
  \node at (2.1,0.95)
    {\(r>0,\quad \alpha\in T_{r-1}\)};

  \foreach \x in {0,1.4,2.8,4.2}
    \node[vertex] at (\x,0) {};

  \draw[colored edge] (0,0) -- (1.4,0);
  \draw[boundary] (1.4,0) -- (2.8,0);
  \draw[colored edge] (2.8,0) -- (4.2,0);

  \node at (0.7,0.4) {\(e_{r-1}\)};
  \node at (2.1,0.4) {\(b_{r-1}\)};
  \node at (3.5,0.4) {\(e_r\)};

  \node at (0.7,-0.4) {\(\alpha\)};
  \node at (2.1,-0.4) {no \(\beta\)};
  \node at (3.5,-0.4) {\(\alpha\)};

  \node[anchor=north] at (2.1,-0.9)
    {after \(\mathcal R_{\mathrm{pre}}\), when needed};
\end{scope}

\begin{scope}[xshift=5.8cm,yshift=-3.8cm]
  \node at (2.1,1.5) {Right boundary};
  \node at (2.1,0.95)
    {\(s<t,\quad \alpha\in T_{s+1}\)};

  \foreach \x in {0,1.4,2.8,4.2}
    \node[vertex] at (\x,0) {};

  \draw[colored edge] (0,0) -- (1.4,0);
  \draw[boundary] (1.4,0) -- (2.8,0);
  \draw[colored edge] (2.8,0) -- (4.2,0);

  \node at (0.7,0.4) {\(e_s\)};
  \node at (2.1,0.4) {\(b_s\)};
  \node at (3.5,0.4) {\(e_{s+1}\)};

  \node at (0.7,-0.4) {\(\alpha\)};
  \node at (2.1,-0.4) {no \(\beta\)};
  \node at (3.5,-0.4) {\(\alpha\)};

  \node[align=center,anchor=north] at (2.1,-0.9)
    {maximality of \(s\) gives \(\beta\in T_{s+1}\)};
\end{scope}

\end{tikzpicture}
\caption{Local continuation and the two boundary obstructions.}
\label{fig:block-kempe-components}
\end{figure}
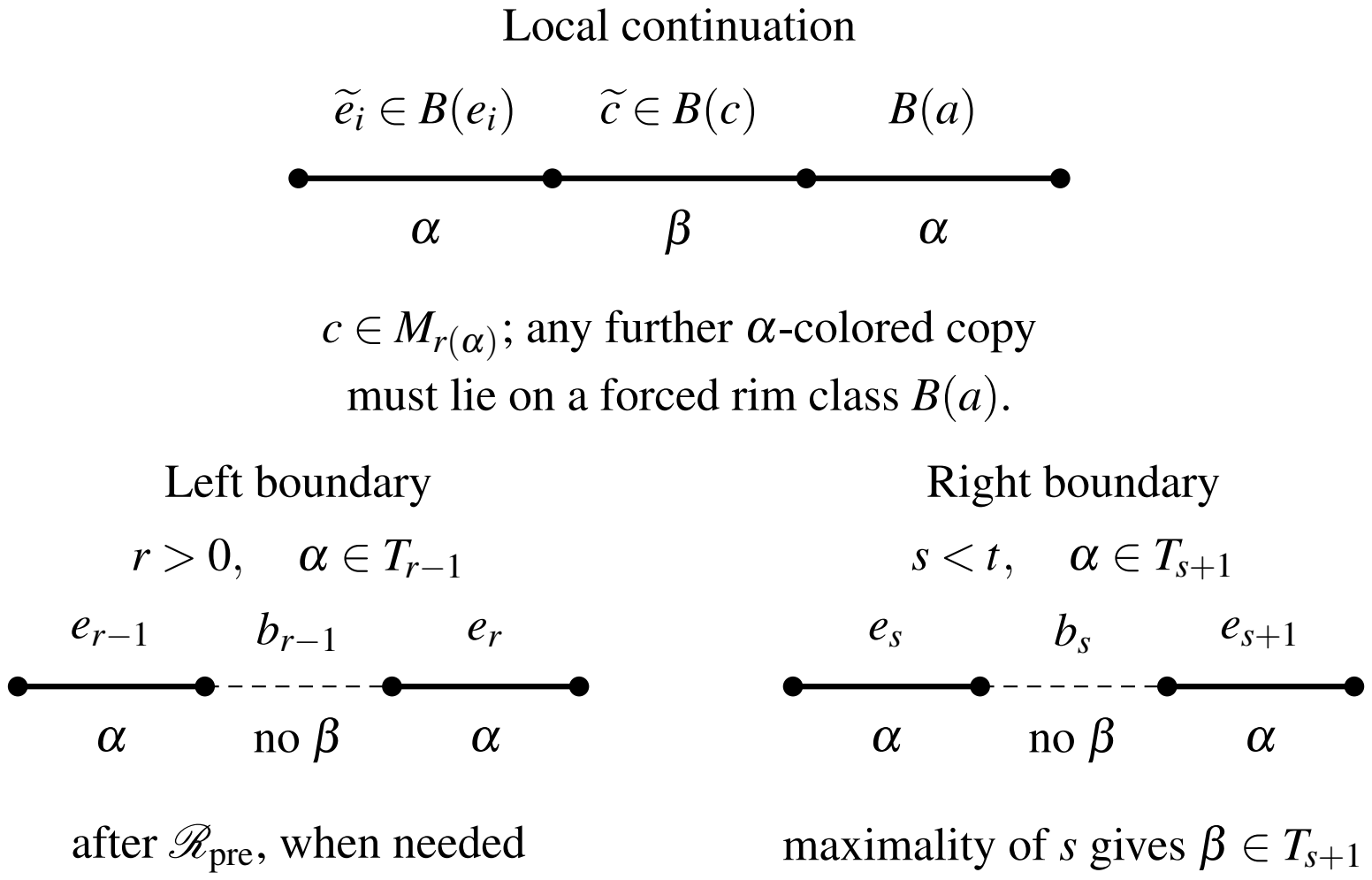

To prove the claim, fix \(r\le i\le s\), and let
\(\widetilde e_i\in B(e_i)\) be the unique
\(\alpha\)-colored copy.
Since \(\beta\in C_i\setminus T_i\), we have
\(\beta\notin\operatorname{Col}_{\widetilde h}(e_i)\)
and \(r(\beta)\notin V(e_i)\).
Thus every \(\beta\)-colored copy incident with
\(\widetilde e_i\) lies on a rim class \(B(c)\)
adjacent to \(e_i\).

Let \(\widetilde c\in B(c)\) be such a
\(\beta\)-colored copy.
Since \(\alpha\in C_i\), the matching \(M_{r(\alpha)}\)
covers the common endpoint of \(e_i\) and \(c\)
through \(c\).
Hence \(c\in M_{r(\alpha)}\), and no
\(\alpha\)-colored spoke is incident with \(B(c)\).
By properness, any \(\alpha\)-colored copy other than
\(\widetilde e_i\) incident with \(\widetilde c\)
must lie on the other rim class adjacent to \(c\).
If its underlying edge \(a\) is non-forced, then
\(a\notin M_{r(\alpha)}\), and
Lemma~\ref{lem:normal-form} gives
\(\alpha\notin\operatorname{Col}_{\widetilde h}(a)\),
a contradiction.
Thus any such \(\alpha\)-colored copy must lie
on a forced rim class.

If this forced rim edge \(a\) lies outside the block,
then \(a\) and \(e_i\) are adjacent in \(\Gamma\).
Consequently, \(a\) belongs to the fixed component
and must be \(e_{r-1}\) or \(e_{s+1}\),
when the corresponding index exists.
Since \(c\in M_{r(\alpha)}\), any occurrence of
\(\alpha\) on either class must be a filler.

At the left boundary, if \(r>0\) and
\(\alpha\in T_{r-1}\), the preliminary step ensures
that
\(\beta\notin\operatorname{Col}_{\widetilde h}(b_{r-1})\).
At the right boundary, if \(s<t\) and
\(\alpha\in T_{s+1}\), maximality of \(s\) gives
\(\beta\in T_{s+1}\), and properness then gives
\(\beta\notin\operatorname{Col}_{\widetilde h}(b_s)\).
Neither boundary can therefore be crossed by
an \((\alpha,\beta)\)-colored path.
Starting from any \(\widetilde e_i\) in the block
and applying the preceding argument along such a path,
we conclude that every \(\alpha\)-colored copy reached
lies in the block, and every \(\beta\)-colored copy
reached lies on an adjacent rim class.
This proves the claim.

\medskip

Define \(\mathcal R_{\mathrm{block}}\) by interchanging
\(\alpha\) and \(\beta\) on all components comprising \(K\).
An interchange on whole two-colored components
preserves properness.
Moreover, even when \(K\) has several components,
the simultaneous interchange changes only the two
color classes \(\alpha\) and \(\beta\);
it is therefore one two-colored recoloring.
By the claim, \(\mathcal R_{\mathrm{block}}\)
replaces \(\alpha\) by \(\beta\) on each \(B(e_i)\),
\(r\le i\le s\), and changes no other forced rim class
or spoke copy.
Its filler sequence is therefore \(T'\).
Every new \(\alpha\)-colored copy lies on a rim edge
\(c\in M_{r(\alpha)}\), and every forced rim class $B(a)$
retains its full set \(Q(a)\).
Hence the resulting coloring is reduced.
Thus \(\mathcal R_{\mathrm{block}}\), preceded by
\(\mathcal R_{\mathrm{pre}}\) when needed, realizes
the block exchange \(T\mapsto T'\) by at most two
two-colored recolorings, with the required
preservation properties.
Applying this construction successively along
\(T^{(0)},\ldots,T^{(N)}\) gives a reduced coloring
\(h'\) with \(h\sim_2 h'\) and
\(T_i(h')=G_i\) for \(0\le i\le t\), as required.
\end{proof}

\subsection{Completion of the proof}

Fix a reduced coloring \(h\) and a total order on the spoke colors.
For each non-forced rim edge \(a\), let \(A(a)\) be the set of spoke colors \(\alpha\) such that \(a\in M_{r(\alpha)}\) and \(\alpha\notin\operatorname{Col}_h(c)\) for every forced rim edge \(c\) adjacent to \(a\). With respect to the fixed order on the spoke colors, let \(K(a)\) be
the set of the first
\(\min\{|B(a)|,|A(a)|\}\) colors in \(A(a)\).

\begin{lemma}
\label{lem:nonforced-canonical}
Let \(h\) be reduced. Then there exists a reduced coloring \(h'\) such
that \(h\sim_2 h'\) and, for every non-forced rim edge \(a\),
\[
\{\alpha\in\operatorname{Col}_{h'}(a):
\alpha\text{ is a spoke color}\}=K(a).
\]
Moreover, \(h'\) agrees with \(h\) on all spoke copies and on every
forced rim class. In particular, every color in
\(\operatorname{Col}_{h'}(a)\setminus K(a)\) is free.
\end{lemma}

\begin{proof}
Throughout this proof, \(h\) denotes the current coloring, updated after each recoloring.
Fix a non-forced rim edge \(a\). By
Lemma~\ref{lem:normal-form}, every spoke color occurring on \(B(a)\)
satisfies \(a\in M_{r(\alpha)}\), and by properness it is absent from
every adjacent forced rim class. Hence
\[
\{\alpha\in\operatorname{Col}_h(a):
\alpha\text{ is a spoke color}\}\subseteq A(a).
\]

Suppose that \(\beta\in K(a)\setminus\operatorname{Col}_h(a)\).
Since \(|K(a)|\le |B(a)|=|\operatorname{Col}_h(a)|\), there exists
\(\alpha\in\operatorname{Col}_h(a)\setminus K(a)\).
Recolor the unique \(\alpha\)-colored copy in \(B(a)\) with \(\beta\).

This replacement is proper. Since \(\beta\in A(a)\), we have
\(a\in M_{r(\beta)}\), so \(r(\beta)\notin V(a)\) and there is no
conflict with the \(\beta\)-colored spoke. Indeed, if \(c\) is a non-forced rim edge
adjacent to \(a\), then \(a\in M_{r(\beta)}\) implies
\(c\notin M_{r(\beta)}\). Thus \(\beta\) is either forbidden on \(c\)
by its root or bad on \(c\), and hence is absent from \(B(c)\) by
properness or Lemma~\ref{lem:normal-form}. If \(c\) is forced, then
\(\beta\notin\operatorname{Col}_h(c)\) by the definition of \(A(a)\).
Thus the replacement is a two-colored recoloring. Since
\(a\in M_{r(\beta)}\), it creates no bad edge and preserves
reducedness.

Repeating this operation gives \(K(a)\subseteq
\operatorname{Col}_h(a)\). If \(|A(a)|\ge |B(a)|\), then
\(|K(a)|=|B(a)|\), so the spoke colors on \(B(a)\) are exactly
\(K(a)\). If \(|A(a)|<|B(a)|\), then \(K(a)=A(a)\); since every spoke
color on \(B(a)\) belongs to \(A(a)\), again the spoke colors on
\(B(a)\) are exactly \(K(a)\). All remaining colors on \(B(a)\) are
therefore free.

Treat the non-forced rim classes one at a time. The recolorings above
change neither spoke copies nor forced rim classes; hence the
forced/non-forced classification and all sets \(A(a)\) and \(K(a)\)
remain fixed, and the asserted form on classes already treated is
preserved. The resulting coloring \(h'\) has the required properties.
\end{proof}

\begin{lemma}
\label{lem:odd-cycle-recoloring}
Let \(C=C_{2m+1}\) be an odd cycle. For every edge-multiplicity vector \(\mathbf b\in\mathbb Z_{\ge0}^{E(C)}\), every positive integer \(k\), and any two proper \(k\)-edge-colorings of the edge-replication multigraph \(C^{(e)}_{\mathbf b}\), the two colorings are \(\sim_2\)-equivalent.
\end{lemma}

\begin{proof}
The line graph of an odd cycle is isomorphic to that odd cycle,
\(L(C_{2m+1})\cong C_{2m+1}\).
Hence the matching polytope of \(C_{2m+1}\) is naturally identified
with the stable set polytope of \(C_{2m+1}\).

Engstr\"om and Nor\'en \cite{EngstromNoren2013}
identify their independent set polytope with
the stable set polytope \cite[Proposition~9.6]{EngstromNoren2013}
and prove that, if a graph is almost
bipartite, the corresponding toric ideal has a squarefree quadratic
Gr\"obner basis; see
\cite[Theorem~8.1]{EngstromNoren2013}.
Since an odd cycle is almost bipartite, the toric ideal of the
stable set polytope of \(C_{2m+1}\), and hence the toric ideal of its
matching polytope, is generated by quadratic binomials.  The assertion
now follows from Theorem~\ref{thm:degree}.
\end{proof}

\begin{proof}[Proof of Theorem~\ref{thm:odd-wheel-recoloring}]
Let \(f\) and \(g\) be proper \(k\)-edge-colorings of the same
edge-replication multigraph \(G\) of the odd wheel \(W\).

\medskip

\noindent\emph{Step 1: spoke copies.}
Since all spoke copies are mutually adjacent, there is a permutation
\(\pi\) of the colors such that
\[
\pi(f(s))=g(s)
\qquad
\text{for every spoke copy }s.
\]
Writing \(\pi\) as a product of transpositions gives
\(f\sim_2\pi\circ f\).
Hence we may assume
\begin{equation}  \label{eq:spoke-agreement}
f(s)=g(s)
\qquad
\text{for every spoke copy }s.
\end{equation}
Thus \(f\) and \(g\) have the same free colors, the same sets \(Q(a)\),
and the same forced rim edges.
By Lemma~\ref{lem:reduction}, we may further assume that both \(f\)
and \(g\) are reduced, without changing \eqref{eq:spoke-agreement}.

\medskip

\noindent\emph{Step 2: forced rim classes.}
Fix a forced component \(e_0,\ldots,e_t\),
and fix a total order on the colors as in the
construction preceding Lemma~\ref{lem:interval-exchange}.
Since \(f\) and \(g\) have the same spoke coloring and
the same multiplicities, they have the same data
\((C_r,d_r)_{0\le r\le t}\) and
\((\lambda_r)_{0\le r<t}\).
Applying Proposition~\ref{prop:forced-canonicalization} to both colorings and replacing them by the resulting \(\sim_2\)-equivalent colorings, we may assume that \(T_r(f)=T_r(g)=G_r\) for \(0\le r\le t\). Doing this successively for every forced component, noting that Proposition~\ref{prop:forced-canonicalization} leaves all forced rim classes outside the current component unchanged, we may assume that \(T_f(a)=T_g(a)\) for every forced rim edge \(a\).
Since, by Lemma~\ref{lem:normal-form},
\[
\operatorname{Col}_h(a)=Q(a)\sqcup T_h(a)
\qquad
(a\text{ forced}),
\]
we obtain
\begin{equation}  \label{eq:forced-color-sets}
\operatorname{Col}_f(a)=\operatorname{Col}_g(a)
\qquad
\text{for every forced rim edge }a.
\end{equation}

\medskip

\noindent\emph{Step 3: non-forced rim classes.}
Apply Lemma~\ref{lem:nonforced-canonical} to \(f\) and \(g\), using the same total order on the spoke colors, and replace \(f\) and \(g\) by the resulting \(\sim_2\)-equivalent colorings. Since the spoke coloring and the color sets in \eqref{eq:forced-color-sets} are common, the corresponding sets \(K(a)\) are also common. Hence, for every non-forced rim edge \(a\),
\[
\{\alpha\in\operatorname{Col}_f(a):
  \alpha\text{ is a spoke color}\}
=
K(a)
=
\{\alpha\in\operatorname{Col}_g(a):
  \alpha\text{ is a spoke color}\}.
\]
All colors outside \(K(a)\) on such a class are free.

Using transpositions inside parallel classes, we may arrange that \(f\) and \(g\) agree on every spoke copy, on every copy over a forced rim edge, and on every copy carrying a color in \(K(a)\) over a non-forced rim edge \(a\). Such a transposition is a two-colored recoloring: the two parallel copies have the same endpoints, and properness ensures that neither of the two colors occurs on any other edge incident with those endpoints.

Let \(G_0\) be the multigraph on \(V(C_{2m+1})\) whose edges are
the remaining rim copies.
Then \(G_0\) is the same for \(f\) and \(g\), and
\[
f(E(G_0)),\,g(E(G_0))\subseteq U,
\]
where \(U\) is the common set of free colors.

Moreover, \(G_0\) has no edge adjacent to a forced rim class.
Indeed, if \(c\) is forced, then
\[
U\subseteq Q(c)\subseteq\operatorname{Col}_f(c)
              =\operatorname{Col}_g(c),
\]
so properness excludes every color in \(U\) from a rim class adjacent
to \(c\).

\medskip

\noindent\emph{Step 4: the residual cycle.}
If \(E(G_0)=\emptyset\),
then \(f=g\), and there is nothing to prove. Suppose
\(E(G_0)\neq\emptyset\). Then \(U\neq\emptyset\).

Identify \(U\) with \([|U|]\). Since \(G_0\) is an edge-replication multigraph of the rim cycle \(C_{2m+1}\), Lemma~\ref{lem:odd-cycle-recoloring} gives
\[
f|_{E(G_0)}
\sim_2
g|_{E(G_0)}.
\]
Undoing this relabeling gives a sequence of two-colored
recolorings of \(G_0\) using only colors in \(U\).

This sequence lifts to \(G\). Indeed, no edge of \(G_0\) is adjacent
to a forced rim class, no color in \(U\) occurs on a spoke, and every
fixed copy on a non-forced rim class has a spoke color. Hence no
recoloring of \(G_0\) creates a conflict with a fixed copy.

Since \(f\) and \(g\) already agree on every copy outside \(G_0\),
the lifted sequence transforms \(f\) into \(g\). Therefore $f\sim_2 g$.
\end{proof}

\section{Quadratic generation for suspension graphs}
\label{sec:characterization}

Theorems~\ref{thm:odd-wheel-recoloring}
and~\ref{thm:degree} give quadratic generation for the matching
polytope of every odd wheel. To pass from odd wheels to arbitrary
suspensions, we use the following results from
\cite{MoriMotomuraOhsugiTsuchiya}.

An \textit{odd subdivision} of a graph \(H\) is a graph obtained from \(H\) by replacing every edge of \(H\) with a path of odd length. In particular, \(H\) itself is an odd subdivision of \(H\). The following characterization for bipartite graphs will be used to obtain obstructions to quadratic generation.

\begin{Theorem}[{\cite[Theorem~1.4]{MoriMotomuraOhsugiTsuchiya}}] \label{thm:bip_quad}
Let \(H\) be a bipartite graph. Then \(I_{\Mc_H}\) is generated by quadratic binomials if and only if \(H\) contains no odd subdivision of \(K_{2,3}\) as a subgraph.
\end{Theorem}

\begin{Proposition}[{\cite[Propositions~2.4 and~6.2]{MoriMotomuraOhsugiTsuchiya}}]
\label{prop:obst}
Let \(G\) be a graph.
\begin{enumerate}[\rm (i)]
\item If \(G'\) is a subgraph of \(G\), then
\(\omega(I_{\Mc_{G'}})\leq \omega(I_{\Mc_G})\).
\item If \(G'\) is an odd subdivision of \(G\), then
\(\omega(I_{\Mc_G})\leq \omega(I_{\Mc_{G'}})\).
\end{enumerate}
\end{Proposition}

We use the convention of {\cite{MoriMotomuraOhsugiTsuchiya}} that a
block is a maximal connected subgraph with no cut vertex.

\begin{Proposition}[{\cite[Lemma~5.3]{MoriMotomuraOhsugiTsuchiya}}]
\label{prop:block}
Suppose that the blocks of a graph \(G\) are \(H_1,\ldots,H_s\).
Then
\[
\omega(I_{\Mc_G})
=
\max\{\omega(I_{\Mc_{H_1}}),\ldots,\omega(I_{\Mc_{H_s}})\}.
\]
\end{Proposition}

Following the notation of \cite{MoriMotomuraOhsugiTsuchiya}, let \(W_d\) denote the wheel on \(d\) vertices. We also use the following observation from \cite[Example~6.1 and the discussion preceding Conjecture~6.7]{MoriMotomuraOhsugiTsuchiya}: if \(d\geq5\) is odd, then \(W_d\) contains an odd subdivision of \(W_5\) as a subgraph, and hence \(\omega(I_{\Mc_{W_d}})\geq4\).
We now prove Theorem~\ref{thm:main}.

\begin{proof}[Proof of Theorem~\ref{thm:main}]
Suppose first that \(I_{\Mc_{\widehat G}}\) is generated by quadratic
binomials. If \(G\) has a vertex of degree at least three, then
\(\widehat G\) contains \(K_{2,3}\) as a subgraph. By
Theorem~\ref{thm:bip_quad}, \(I_{\Mc_{K_{2,3}}}\) is not generated by
quadratic binomials, so \(\omega(I_{\Mc_{K_{2,3}}})\geq 3\).
Proposition~\ref{prop:obst} then gives
\(3\leq \omega(I_{\Mc_{K_{2,3}}})\leq \omega(I_{\Mc_{\widehat G}})\),
a contradiction. Thus every vertex of \(G\) has degree at most two,
and hence every connected component of \(G\) is a path or a cycle.

Suppose that \(G\) contains an even cycle \(C_{2\ell}\). Then
\(\widehat G\) contains \(\widehat{C_{2\ell}}=W_{2\ell+1}\) as a
subgraph. Since \(2\ell+1\) is odd, the observation above gives
\(\omega(I_{\Mc_{W_{2\ell+1}}})\geq 4\). Hence
Proposition~\ref{prop:obst} yields
\(4\leq \omega(I_{\Mc_{W_{2\ell+1}}})\leq \omega(I_{\Mc_{\widehat G}})\),
a contradiction. Therefore \(G\) has no even cycle, and every
connected component of \(G\) is either a path or an odd cycle.

Conversely, suppose that every connected component of \(G\) is either
a path or an odd cycle, and let \(H_1,\ldots,H_t\) be the connected
components of \(G\).
The blocks of \(\widehat G\) are precisely
$\widehat H_1,\ldots,\widehat H_t$.
To see this, let \(v\) be the suspension vertex. Each \(\widehat H_i\) is connected and has no cut vertex: deleting \(v\) leaves the connected graph \(H_i\), while deleting any vertex of \(H_i\) leaves a connected graph because \(v\) is adjacent to every remaining vertex. This also covers \(H_i=K_1\), in which case \(\widehat H_i=K_2\). On the other hand, any connected subgraph of \(\widehat G\) containing vertices from two distinct components of \(G\) must contain \(v\), and deleting \(v\) disconnects that subgraph. Hence each \(\widehat H_i\) is maximal among connected subgraphs with no cut vertex.
By Proposition~\ref{prop:block},
\(\omega(I_{\Mc_{\widehat G}})=\max_{1\leq i\leq t}\omega(I_{\Mc_{\widehat H_i}})\).

If \(H_i\) is an odd cycle, then \(\widehat H_i\) is an odd wheel, so
Theorems~\ref{thm:odd-wheel-recoloring} and~\ref{thm:degree} give
\(\omega(I_{\Mc_{\widehat H_i}})=2\). If \(H_i\) is a path, choose an
odd cycle \(C\) containing \(H_i\) as a subgraph. Then
\(\widehat H_i\subseteq\widehat C\), and \(\widehat C\) is an odd
wheel. Thus Proposition~\ref{prop:obst} and
Theorems~\ref{thm:odd-wheel-recoloring} and~\ref{thm:degree} give
\(\omega(I_{\Mc_{\widehat H_i}})
\leq \omega(I_{\Mc_{\widehat C}})=2\).
Therefore \(\omega(I_{\Mc_{\widehat G}})=2\), as desired.
\end{proof}

\section{Unbounded generator degrees and edge-coloring transformations}
\label{sec:unbounded}

\subsection{Small counterexamples and vertex deletion}
\label{subsec:counterexamples}
We give two small counterexamples to the degree-four
conjectures of Mori, Motomura, Ohsugi, and Tsuchiya
\cite[Conjectures~1.5 and~1.6]{MoriMotomuraOhsugiTsuchiya}.
The first graph is cubic. The second yields a counterexample on
nine vertices by vertex deletion.
For each perfect matching \(M\), let \(z_M\) denote
the corresponding variable.

\begin{Example}\label{ex:cubic-counterexample}
Nikolay Ulyanov~\cite{hanrei1}
communicated the cubic graph \(H_1\)
in Figure~\ref{fig:cubic-counterexample}.
Delete the edges \(\{6,10\}\), \(\{11,13\}\), and \(\{1,14\}\) from \(H_1\).
Since \(S=\{0,1,2,3,11,13,14,17\}\) is now independent, each remaining
perfect matching contains exactly one of the four edges \(e_i\) disjoint
from \(S\). 
For each \(i\), delete the endpoints of \(e_i\)
and the other three edges \(e_j\), then repeatedly remove a leaf
together with its neighbor. The remaining cycles are listed below
in cyclic order.
\[
\begin{array}{c|c|l}
 i & e_i & \text{remaining cycle}\\ \hline
 1 & \{4,5\}   & (0,8,3,7,2,9,11,10,17,16,13,12)\\
 2 & \{6,7\}   & (0,8,3,5,14,15,17,10,11,9,2,4)\\
 3 & \{8,9\}   & (0,12,13,16,17,15,14,5,3,7,2,4)\\
 4 & \{12,15\} & (0,4,2,7,3,8)
\end{array}
\]
Thus exactly two perfect matchings \(M_i,N_i\) contain
\(e_i\) in the reduced graph. On the listed cycle they use alternate
edges, starting with the first and second edges, respectively.
For example, \(M_1\) contains \(\{0,8\}\) and \(\{3,7\}\),
whereas \(N_1\) contains \(\{8,3\}\) and \(\{7,2\}\).
Writing \(z_i=z_{M_i}\) and \(w_i=z_{N_i}\), we obtain
\[
 f_1=z_1z_2z_3z_4^2-w_1w_2w_3w_4^2\in I_{\mathcal P_{H_1}}.
\]
The three edges deleted initially have multiplicity zero and the \(e_i\) have
multiplicities \(a=(1,1,1,2)\). Thus every monomial in the common
fiber has the form \(\prod_{i=1}^4 z_i^{x_i}w_i^{a_i-x_i}\).
Comparing multiplicities of \(\{2,9\},\{3,5\},\{0,4\}\) gives
\(x_1=x_2\), \(x_2=x_3\), and \(x_4=x_2+x_3\), respectively.
Hence \((x_1,x_2,x_3,x_4)\) is either \(0\) or \(a\), so the fiber consists of the two relatively
prime terms of \(f_1\). Thus \(f_1\) is indispensable and
\(\omega(I_{\mathcal P_{H_1}})\geq 5\).
\end{Example}

\begin{Example}\label{ex:petersen}
Let \(H_2\) be the Petersen graph with the edge \(b_0b_1\) added,
as in Figure~\ref{fig:petersen-counterexample}.
Hans Raj Tiwary~\cite{hanrei2}
communicated this example through his AI research assistant, Emmy,
who found it while working on a different problem suggested by Tiwary.
We include a verification for completeness.
\begin{figure}[htbp]
  \centering
  \setlength{\captionindent}{0pt}
  \begin{minipage}[b]{.52\linewidth}
    \centering
    \begin{tikzpicture}[
      x=1.15cm, y=1.28cm,
      line width=.65pt, line cap=round, line join=round,
      vertex/.style={circle, draw, fill=white, line width=.55pt,
                     inner sep=0pt, minimum size=5.3mm, font=\small},
      overpass/.style={preaction={draw=white, line width=3.2pt}}
    ]
      \foreach \v/\x/\y in {
        0/-2.92/.92, 4/-2/1.30, 5/-1.08/.92, 3/-.70/0,
        7/-1.08/-.92, 2/-2/-1.30, 9/-2.92/-.92, 8/-3.30/0,
        14/1.08/.92, 15/2/1.30, 12/2.92/.92, 13/3.30/0,
        11/2.92/-.92, 10/2/-1.30, 6/1.08/-.92, 1/.70/0,
        17/2/.55, 16/2.55/0}
        \coordinate (v\v) at (\x,\y);

      \draw (v0)--(v4)--(v5)--(v3)--(v7)--(v2)--(v9)--(v8)--cycle;
      \draw (v14)--(v15)--(v12)--(v13)--(v11)--(v10)--(v6)--(v1)--cycle;
      \draw (v4)--(v2);
      \draw[overpass] (v8)--(v3);
      \draw (v15)--(v17)--(v10);
      \draw[overpass] (v1)--(v16)--(v13);
      \draw (v17)--(v16);
      \draw (v5)--(v14) (v7)--(v6);

      \draw (v0) .. controls (-3.17,1.61) and (-3.10,1.87) .. (-2.35,1.87)
        -- (2.35,1.87) .. controls (3.10,1.87) and (3.17,1.61) .. (v12);
      \draw (v9) .. controls (-3.17,-1.61) and (-3.10,-1.87) .. (-2.35,-1.87)
        -- (2.35,-1.87) .. controls (3.10,-1.87) and (3.17,-1.61) .. (v11);

      \foreach \v in {0,...,17}
        \node[vertex] at (v\v) {$\v$};
    \end{tikzpicture}
    \caption{The cubic counterexample \(H_1\).}
    \label{fig:cubic-counterexample}
  \end{minipage}\hfill
  \begin{minipage}[b]{.46\linewidth}
    \centering
    \begin{tikzpicture}[
      line width=.65pt, line cap=round, line join=round,
      vertex/.style={circle, draw, fill=white, line width=.55pt,
                     inner sep=0pt, minimum size=5.5mm, font=\small},
      overpass/.style={preaction={draw=white, line width=3.2pt}}
    ]
      \foreach \i in {0,...,4}{
        \coordinate (a\i) at ({90-72*\i}:2.42cm);
        \coordinate (b\i) at ({90-72*\i}:1.35cm);
      }
      \draw (a0)--(a1)--(a2)--(a3)--(a4)--cycle;
      \foreach \i in {0,...,4}
        \draw (a\i)--(b\i);
      \foreach \i/\j in {0/2,2/4,4/1,1/3,3/0}
        \draw[overpass] (b\i)--(b\j);
      \draw[line width=.9pt, dash pattern=on 3.4pt off 2.3pt] (b0)--(b1);

      \foreach \i in {0,...,4}{
        \node[vertex] at (a\i) {$a_{\i}$};
        \node[vertex] at (b\i) {$b_{\i}$};
      }
    \end{tikzpicture}
    \caption{\(H_2\) with \(b_0b_1\) dashed.}
    \label{fig:petersen-counterexample}
  \end{minipage}
\end{figure}
The Petersen graph has six perfect matchings. Using \(b_0b_1\) forces
\(a_3b_3\), leaving a \(6\)-cycle. Thus \(H_2\) has the following eight
perfect matchings.
\[
\begingroup
\setlength{\arraycolsep}{4pt}
\begin{array}{c|ccccc@{\qquad}c|ccccc}
 S & a_0b_0 & a_3b_3 & a_1b_1 & a_2b_2 & a_4b_4 & P_0 & a_0b_0 & b_1b_3 & a_1a_2 & b_2b_4 & a_3a_4\\
 P_4 & a_2a_3 & b_1b_3 & a_0a_1 & b_0b_2 & a_4b_4 & P_1 & a_2a_3 & b_0b_3 & a_1b_1 & b_2b_4 & a_0a_4\\
 P_2 & b_1b_4 & b_0b_3 & a_0a_1 & a_2b_2 & a_3a_4 & P_3 & b_1b_4 & a_3b_3 & a_1a_2 & b_0b_2 & a_0a_4\\
 B & b_0b_1 & a_3b_3 & a_1a_2 & b_2b_4 & a_0a_4 & A & b_0b_1 & a_3b_3 & a_0a_1 & a_2b_2 & a_4b_4
\end{array}
\endgroup
\]
Comparing corresponding columns and counting \(A\) and \(B\) twice gives
\[
 f_2=z_S z_{P_4}z_{P_2}z_B^2-z_{P_0}z_{P_1}z_{P_3}z_A^2
 \in I_{\mathcal P_{H_2}}.
\]
For a binomial in \(I_{\mathcal P_{H_2}}\), let \(d_M\) be the difference
between the exponents of \(z_M\) in its two terms.
Comparing multiplicities in the first two edge columns of each half gives
\[
 d_S=-d_{P_0}=d_{P_4}=-d_{P_1}=d_{P_2}=-d_{P_3},
 \qquad d_B=-d_A.
\]
The edge \(a_0a_1\) gives \(d_A=-d_{P_4}-d_{P_2}=-2d_S\).
Thus every binomial in \(I_{\mathcal P_{H_2}}\) is divisible by \(f_2\),
so \(I_{\mathcal P_{H_2}}=\langle f_2\rangle\).
The common fiber therefore consists of the two terms of \(f_2\).
\end{Example}

For \(i=1,2\), the quintic \(f_i\) remains indispensable in
\(I_{\mathcal M_{H_i}}\) because \(\mathcal P_{H_i}\) is a face of
\(\mathcal M_{H_i}\) and Lemma~\ref{lem:face-generators} applies. 
The next proposition gives a smaller
counterexample by vertex deletion.

\begin{Proposition}\label{prop:vertex-deletion}
Let \(H\) be a finite simple graph with a perfect matching, let
\(v\in V(H)\), and put \(G=H-v\). The coordinate projection onto
\(\mathbb R^{E(G)}\) restricts to an integral affine isomorphism from
\(\mathcal P_H\) onto a face of \(\mathcal M_G\). In particular,
\[
\omega(I_{\mathcal P_H})\leq\omega(I_{\mathcal M_G}).
\]
Under the induced identification of variables, every indispensable
binomial of \(I_{\mathcal P_H}\) remains indispensable in \(I_{\mathcal M_G}\).
\end{Proposition}

\begin{proof}
Write \(|V(H)|=2n\) and \(N=N_H(v)\). For \(A\subseteq E(G)\), put
\(x(A)=\sum_{e\in A}x_e\), and let \(\delta_G(u)\) be the set of edges
of \(G\) incident with \(u\). In \(\mathcal M_G\) the equalities
\[
x(E(G))=n-1,
\qquad
x(\delta_G(u))=1 \quad (u\in V(G)\setminus N)
\]
define a face \(F\), since a matching of \(G\) has at most \(n-1\) edges
and covers each vertex at most once.
Its vertices correspond precisely to the matchings of \(G\) that leave
a single vertex \(w\in N\) uncovered.

Deleting the edge incident with \(v\) from a perfect matching of \(H\)
gives such a matching of \(G\). Conversely, adding \(vw\) gives its
unique extension to a perfect matching of \(H\). The inverse projection
sends \(x\in F\) to the vector \(y\) given by
\[
y_e=x_e \quad (e\in E(G)),
\qquad
y_{vw}=1-x(\delta_G(w)) \quad (w\in N).
\]
This proves the integral affine isomorphism.
Both assertions about the toric ideals now follow from
Lemma~\ref{lem:face-generators}.
\end{proof}

In particular, \(H_2-b_0\) is the Petersen graph with one vertex deleted.
By Proposition~\ref{prop:vertex-deletion}, the toric ideal of its matching polytope has an
indispensable quintic. This gives a counterexample on nine vertices.

The edge multiplicities in either term of \(f_2\) give a
\(5\)-regular multigraph on ten vertices. Changing at most four
color classes preserves a factor and hence cannot connect the two
relatively prime monomials in the fiber. This disproves Asratian's
conjecture~\cite{Asratian1998} (see Section~\ref{subsec:trans-index}).

\subsection{Wheels with subdivided spokes}\label{subsec:subdivided-wheels}
For odd \(n\), Theorems~\ref{thm:odd-wheel-recoloring} and~\ref{thm:degree}
give quadratic generation for the wheel with rim \(C_n\). We show
that subdividing each spoke once forces a minimal generator of
degree \(n\), whether \(n\) is odd or even.

For odd \(n=2k+1\), 
the graph \(B_n\) defined in Theorem~\ref{thm:subdivided-wheel} below
coincides with the graph
\(G(k,\emptyset)\) introduced by Norine and Thomas
\cite[Section~3]{NorineThomas2008} in their study of minimally
non-Pfaffian graphs. For \(k\geq 2\), the description of its perfect
matchings and the key incidence observation used below already appear
in their proof of Theorem~3.3. We give a self-contained argument valid
for all \(n\geq 3\) and derive the corresponding consequences for toric
ideals.

\begin{Theorem}\label{thm:subdivided-wheel}
For \(n\ge3\), let \(G_n\) be obtained from the wheel with rim \(C_n\)
by subdividing each spoke once. Form \(B_n\) from \(G_n\) by adding a
vertex \(b\) adjacent precisely to the \(n\) subdivision vertices.
Then the following hold.
\begin{enumerate}[{\rm (i)}]
\item \(I_{\mathcal M_{G_n}}\) has an indispensable binomial of degree \(n\).
\item \(I_{\mathcal P_{B_n}}\) is a principal ideal generated by a
binomial of degree \(n\).
\end{enumerate}
\end{Theorem}

\begin{proof}
We first prove (ii). 
Let \(v\) be the hub, let \(x_1,\ldots,x_n\)
be the rim vertices in cyclic order, and let \(y_i\) be the subdivision
vertex on the spoke from \(v\) to \(x_i\). With indices taken modulo
\(n\), write
\[
a_i=x_ix_{i+1},\qquad p_i=v y_i,\qquad q_i=x_iy_i,\qquad t_i=by_i.
\]
In any perfect matching of \(B_n\), the vertices \(v\) and \(b\)
are matched to distinct vertices \(y_j\) and \(y_k\), respectively.
Every other \(y_\ell\) must be matched to \(x_\ell\). This leaves
only \(x_j\) and \(x_k\), which must therefore be adjacent on the rim.
Conversely, either ordering of the endpoints of a rim edge determines
a unique perfect matching. With \(D_i=\{q_j:j\notin\{i,i+1\}\}\),
the \(2n\) perfect matchings are
\[
N_i^+=D_i\cup\{{a_i},p_i,t_{i+1}\},\qquad
N_i^-=D_i\cup\{{a_i},p_{i+1},t_i\}
\qquad(1\le i\le n).
\]
Consider the two monomials
\[
U=\prod_{i=1}^n z_{N_i^+},\qquad V=\prod_{i=1}^n z_{N_i^-}.
\]
Both use each {\(a_i\)}, \(p_i\) and \(t_i\) once and each \(q_i\)
exactly \(n-2\) times. Thus \(U-V\in I_{\mathcal P_{B_n}}\).

For a nonzero binomial in \(I_{\mathcal P_{B_n}}\), let \(d_i^\pm\)
be the exponent of \(z_{N_i^\pm}\) in its first term minus that in
its second term. Comparing the multiplicities of {\(a_i\)} and \(p_i\),
respectively, gives
\[
d_i^+ + d_i^-=0,\qquad d_i^+ + d_{i-1}^-=0.
\]
It follows that \(d_i^+=m\) and \(d_i^-=-m\) for all \(i\), for a
single integer \(m\). Interchanging the two terms if necessary, we
may assume \(m>0\). After removing a common monomial factor and
rescaling, the binomial is \(U^m-V^m\), which is divisible by
\(U-V\). Since toric ideals are generated by binomials, this proves
\(I_{\mathcal P_{B_n}}=\langle U-V \rangle\).
In particular, \(U-V\) is indispensable.
Since \(B_n-b=G_n\), Proposition~\ref{prop:vertex-deletion} now gives (i).
\end{proof}

Since \(G_n\) is planar, Theorem~\ref{thm:subdivided-wheel} proves
Theorem~\ref{thm:unbounded}. Moreover, Proposition~\ref{prop:obst} (i)
gives \(\omega(I_{\mathcal M_{\widehat{G_n}}})\ge n\), so there is no
uniform bound even for suspensions.

\begin{Corollary}\label{cor:complete-lower-bound}
For every \(d\ge9\),
\[
\omega(I_{\mathcal M_{K_d}})
\ge \max\left\{5,\left\lfloor\frac{d-1}{2}\right\rfloor\right\}.
\]
\end{Corollary}

\begin{proof}
Put \(n=\lfloor(d-1)/2\rfloor\). Since \(G_n\) has \(2n+1\le d\)
vertices, Proposition~\ref{prop:obst}~(i) and
Theorem~\ref{thm:subdivided-wheel} (i) give
\(\omega(I_{\mathcal M_{K_d}})\ge n\). The bound of five follows
from Example~\ref{ex:petersen} and
Proposition~\ref{prop:vertex-deletion}, since \(H_2-b_0\) is a
subgraph of \(K_d\) for every \(d\geq 9\). 
\end{proof}

\subsection{The edge chromatic transformation index}
\label{subsec:trans-index}
Asratian~\cite{Asratian1998} conjectured that, for \(t\geq 5\),
any two proper \(t\)-edge-colorings of a \(t\)-regular graph can be
joined by changing at most four color classes at a time.
Theorem~\ref{thm:transformation-index} answers the question of Asratian
and Casselgren~\cite[Problem~1.4]{AsratianCasselgren2025} in the negative.
For each \(n\ge5\), it also gives a simple \(n\)-regular counterexample
to this conjecture.

The case \(n=4\) of Theorem~\ref{thm:transformation-index} follows from
an example of Asratyan and Mirumyan~\cite{AsratyanMirumyan1993}.
They showed that deleting a perfect matching from \(K_6\) gives a graph
with two proper \(4\)-edge-colorings that cannot be joined by changing
at most three color classes at a time.

To prove Theorem~\ref{thm:transformation-index}, we use the
binomial \(U-V\) from the proof of
Theorem~\ref{thm:subdivided-wheel} to construct two edge colorings
of the same regular multigraph.
Norine and Thomas~\cite[proof of Theorem~2.6]{NorineThomas2008Signs}
used the same idea in their study of Pfaffian labelings.

\begin{proof}[Proof of Theorem~\ref{thm:transformation-index}]
Let \(Y_n\) be the multigraph obtained from \(B_n\) by replacing
each edge \(q_i=x_iy_i\), \(1\le i\le n\), by \(n-2\) parallel
copies and leaving all other edges unchanged.
By the edge multiplicities computed in the proof of
Theorem~\ref{thm:subdivided-wheel}, each of the monomials \(U\)
and \(V\) yields a decomposition of \(Y_n\) into \(n\) perfect
matchings.
Thus \(Y_n\) is \(n\)-regular and \(\chi'(Y_n)=n\).

For a proper \(n\)-edge-coloring \(f\) of \(Y_n\), let \(M_j(f)\)
be the projection of the \(j\)-th color class onto \(B_n\).
Since \(Y_n\) is \(n\)-regular, each \(M_j(f)\) is a perfect
matching of \(B_n\). Set
\[
\mu(f)=\prod_{j=1}^n z_{M_j(f)}.
\]
Suppose that two such colorings \(f\) and \(g\) differ
precisely on the colors in \(J\subsetneq[n]\).
Since the corresponding color classes together cover
the same edges of \(Y_n\), we have
\[
\prod_{j\in J}z_{M_j(f)}-\prod_{j\in J}z_{M_j(g)}
\in I_{\mathcal P_{B_n}}.
\]
Since \(|J|<n\), Theorem~\ref{thm:subdivided-wheel} (ii)
implies that this difference is zero.
Hence \(\mu(f)=\mu(g)\).
As both \(U\) and \(V\) occur as values of \(\mu\)
and \(U\ne V\), we conclude that
\(
\chi'_{\mathrm{trans}}(Y_n)=n.
\)

Following the construction in the proof of
\cite[Proposition~5.1]{AsratianCasselgren2025},
we replace each edge \(e=uw\) of \(Y_n\) by a fresh copy of
\(K_{n,n}\) with one edge \(s_e t_e\) deleted, adding the edges
\(us_e\) and \(t_e w\).
The resulting graph \(X_n\) is simple and \(n\)-regular.
As shown in that proof,
\(
\chi'(X_n)=n\) and \(\chi'_{\mathrm{trans}}(X_n)\ge
\chi'_{\mathrm{trans}}(Y_n).
\)
Hence
\(
\chi'_{\mathrm{trans}}(X_n)=\chi'(X_n)=n.
\)
\end{proof}

\section{Perfect matching polytopes of planar graphs}
\label{sec:planar-perfect}

The relation \(U-V\) from Section~\ref{subsec:subdivided-wheels}
already has the degree we need. The difficulty is planarity.
Contracting the rim of \(B_n\) to one vertex gives a \(K_{3,n}\)
minor, with the contracted vertex, \(v\), and \(b\) in one part.
We replace each pair \(x_i,y_i\) by a quadrilateral. This lets
us draw \(v\) and \(b\) on opposite sides of the ring. We will
use the two perfect matchings of a quadrilateral to lift \(U-V\).

\subsection{The graph and its perfect matchings}
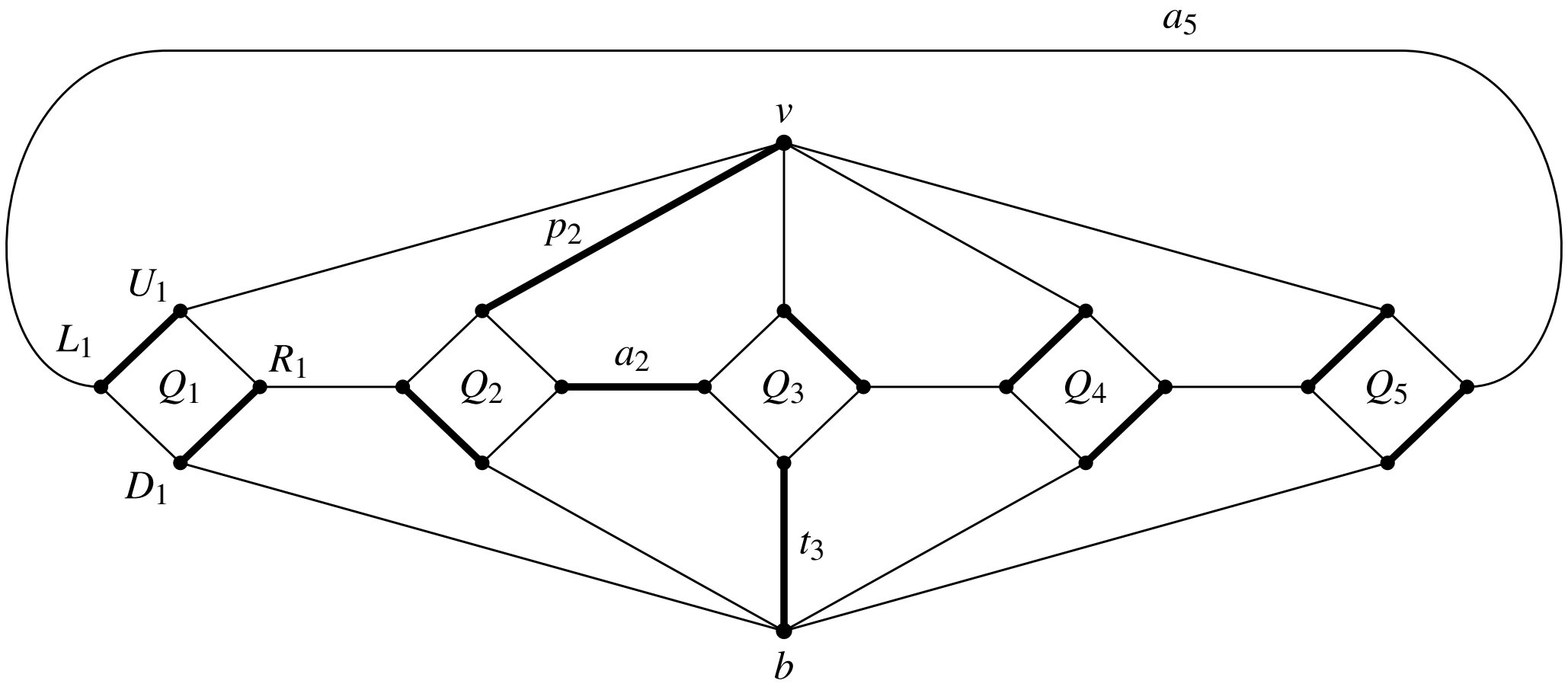
\begin{figure}[htbp]
\centering
\begin{tikzpicture}[x=1cm,y=1cm,line cap=round,line join=round,
  font=\small, line width=.55pt, chosen/.style={line width=1.8pt}]
  \coordinate (v) at (0,2.12);
  \coordinate (b) at (0,-2.12);
  \foreach \i in {1,...,5}{
    \begin{scope}[shift={({2.62*(\i-3)},0)}]
      \coordinate (L\i) at (-.69,0);
      \coordinate (U\i) at (0,.66);
      \coordinate (R\i) at (.69,0);
      \coordinate (D\i) at (0,-.66);
      \node at (0,0) {\(Q_{\i}\)};
    \end{scope}
    \draw (L\i)--(U\i)--(R\i)--(D\i)--cycle;
    \draw (v)--(U\i) (b)--(D\i);
  }
  \draw (R1)--(L2) (R2)--(L3) (R3)--(L4) (R4)--(L5);
  \draw (L1) .. controls (-7.15,0) and (-7.05,2.92) .. (-5.35,2.92)
      -- (5.35,2.92) .. controls (7.05,2.92) and (7.15,0) .. (R5);
  \foreach \i in {1,4,5}
    \draw[chosen] (L\i)--(U\i) (R\i)--(D\i);
  \draw[chosen] (v)--(U2) (D2)--(L2) (R2)--(L3) (U3)--(R3) (b)--(D3);
  \foreach \i in {1,...,5}
    \foreach \a in {L,U,R,D} \fill (\a\i) circle (1.8pt);
  \fill (v) circle (2pt) node[above=1pt] {\(v\)};
  \fill (b) circle (2pt) node[below=1pt] {\(b\)};
  \node[above left,inner sep=2pt] at (U1) {\(U_1\)};
  \node[above left,inner sep=2pt,xshift=1pt,yshift=5pt] at (L1) {\(L_1\)};
  \node[above right,inner sep=2pt] at (R1) {\(R_1\)};
  \node[below left,inner sep=2pt] at (D1) {\(D_1\)};
  \node[above] at (-1.31,0) {\(a_2\)};
  \node[above] at (3.45,2.92) {\(a_5\)};
  \node at (-1.91,1.34) {\(p_2\)};
  \node[right] at (0,-1.38) {\(t_3\)};
\end{tikzpicture}
\caption{A plane drawing of \(H_5\). The thick edges form a perfect
matching of type \((2,+)\). On each of \(Q_1,Q_4,Q_5\) the
matching can be changed independently.}
\label{fig:planar-perfect}
\end{figure}

Fix \(n\geq 5\). Take \(n\) pairwise vertex-disjoint quadrilaterals
\[
Q_i=L_iU_iR_iD_iL_i
\qquad (i\in\mathbb Z/n\mathbb Z)
\]
and two additional vertices \(v,b\). 
Here \(L,U,R,D\) stand for left, up, right, and down,
respectively, as in Figure~\ref{fig:planar-perfect}.
To form \(H_n\), add the edges
\[
a_i=R_iL_{i+1},\qquad p_i=vU_i,\qquad t_i=bD_i
\qquad (i\in\mathbb Z/n\mathbb Z).
\]
Arrange the quadrilaterals in a ring, with \(U_i\) facing inwards
and \(D_i\) facing outwards. Draw the edges \(p_i\) inside the ring
and the edges \(t_i\) outside it. This gives a plane embedding of
\(H_n\), a connected simple graph with \(4n+2\) vertices and \(7n\)
edges. See Figure~\ref{fig:planar-perfect}.
Every edge of \(Q_j\) joins \(\{U_j,D_j\}\) to \(\{L_j,R_j\}\).
Hence a perfect matching \(M\) satisfies
\[
 |M\cap\{p_j,t_j\}|=|M\cap\{a_{j-1},a_j\}|.
\]
Summing over \(j\) gives \(2=2|M\cap\{a_1,\ldots,a_n\}|\),
and hence $|M\cap\{a_1,\ldots,a_n\}|=1 $.
If \(a_i\in M\), exactly one of \(p_i,t_i\) and exactly one of
\(p_{i+1},t_{i+1}\) belong to \(M\). The two possibilities are
\[
\begin{array}{c|c|c}
\text{type of }M & \text{edges outside the quadrilaterals}
 & \text{forced edges in }Q_i\text{ and }Q_{i+1}\\ \hline
(i,+)&a_i,\ p_i,\ t_{i+1}&D_iL_i,\ U_{i+1}R_{i+1}\\
(i,-)&a_i,\ p_{i+1},\ t_i&L_iU_i,\ R_{i+1}D_{i+1}.
\end{array}
\]
Once the type of a perfect matching \(M\) is fixed, the edges
of \(M\) inside \(Q_i\) and \(Q_{i+1}\) are uniquely determined,
as shown in the table.
We call these two edges the \emph{forced edges} of \(M\).
We say that \(Q_j\) is \emph{free} in \(M\) if
\(j\notin\{i,i+1\}\).
On each free \(Q_j\) we may independently choose either of its
two perfect matchings.
We label them
\[
 A_j^+=\{D_jL_j,U_jR_j\},
 \qquad
 A_j^-=\{L_jU_j,R_jD_j\}.
\]
The signs agree with the two rows of the table. For instance,
the forced edges in \(Q_j\) for the types \((j,+)\) and
\((j-1,+)\) together form \(A_j^+\).

\subsection{Lifting one relation}\label{subsec:planar-lift}
Write \(I_n=I_{\Pc_{H_n}}\). Recall that the perfect matchings
of \(B_n\) are \(N_i^+,N_i^-\) and that
\[
 I_{\Pc_{B_n}}=\langle U-V\rangle,\qquad
 U=\prod_i z_{N_i^+},\qquad V=\prod_i z_{N_i^-}.
\]

\begin{proof}[Proof of Theorem~\ref{thm:planar-perfect}]
Send each perfect matching of \(H_n\) to the perfect matching
of \(B_n\) of the same type. This gives a ring homomorphism
\[
 \varphi(z_M)=z_{N_i^\varepsilon}
 \quad\text{if \(M\) has type \((i,\varepsilon)\)}.
\]
It preserves all binomial relations. Indeed, it keeps the coordinates
of \(a_i,p_i,t_i\) and recovers the coordinate of \(q_i\) in
\(B_n\) as \(1-x_{p_i}-x_{t_i}\). Hence
\begin{equation}\label{eq:planar-projection}
 \varphi(I_n)\subseteq\langle U-V\rangle.
\end{equation}
Since \(U-V\) has degree \(n\), every homogeneous element of \(I_n\)
of degree less than \(n\) maps to zero. 
We need only find a
relation of degree \(n\) that survives this map.
Take one matching \(M_i^+\) of each type \((i,+)\) and one
matching \(M_i^-\) of each type \((i,-)\). We want
\[
 P=\prod_{i=1}^n z_{M_i^+}
 \qquad\text{and}\qquad
 N=\prod_{i=1}^n z_{M_i^-}
\]
to use every edge equally often. The edges \(a_j,p_j,t_j\) each
occur once on either side, so we can work on one \(Q_j\) at a time.
Fix \(j\).
Since \(M_i^\pm\) has a forced edge in \(Q_j\) if and only if
\(i=j-1\) or \(i=j\), exactly two factors in each product
have a forced edge in \(Q_j\).
The forced edges of \(M_{j-1}^+\) and \(M_j^+\) together form
\(A_j^+\), while those of \(M_{j-1}^-\) and \(M_j^-\)
together form \(A_j^-\).
The remaining \(n-2\) factors in each product are free at \(Q_j\).
To make the edge multiplicities agree, we choose \(A_j^-\)
in all \(n-2\) free factors of \(P\).
For \(N\), we choose \(A_j^+\) in one free factor and
\(A_j^-\) in the remaining \(n-3\) free factors.
The contributions to \(Q_j\), counted with multiplicity, are
\[
\begin{array}{c|c|c|c}
 & \text{forced edges} & \text{free choices} & \text{total}\\ \hline
 P & A_j^+ & (n-2)A_j^- & A_j^+ + (n-2)A_j^-\\
 N & A_j^- & A_j^+ + (n-3)A_j^- & A_j^+ + (n-2)A_j^-
\end{array}
\]
For instance, we can use \(M_{j-2}^-\) for the exceptional
choice at \(Q_j\). The choices for different \(j\) are independent.
We have obtained
\begin{equation}\label{eq:planar-lift}
 P-N\in I_n,\qquad \varphi(P)=U,\qquad \varphi(N)=V .
\end{equation}
Thus \(P-N\) cannot be generated by relations of degree less than
\(n\). This proves the assertion.
\end{proof}

\section{Cut ideals and binary hierarchical models}
\label{sec:planar-cuts}

We use the relation from Section~\ref{sec:planar-perfect} twice.
For cuts, the perfect matching polytope occurs as a face.
For the binary graph model, each cut gives two complementary
states, and we use both.

\subsection{Cut ideals of planar graphs}\label{subsec:cut-ideals}
For \(S\subseteq V(G)\), let
\[
 \delta_G(S)=\{uv\in E(G):|\{u,v\}\cap S|=1\}.
\]
For example, $\delta_G(\emptyset) = \emptyset$.
Write \(\rho(F)\) for the incidence vector of an edge set \(F\subseteq E(G)\).
The \emph{cut polytope} of \(G\) is
\[
 \operatorname{Cut}(G)=
 \operatorname{conv}\{\rho(\delta_G(S)):S\subseteq V(G)\}.
\]
For a connected graph with at least one edge, its toric ideal is the
cut ideal of Sturmfels and Sullivant~\cite{SturmfelsSullivant2008}.
We recall the following consequence of Barahona's construction
\cite{Barahona1993}, as described in
\cite[Section~6.6]{CCZ2013}.
Lee~\cite[Section~5]{Lee2026} also uses symmetric difference
with a fixed perfect matching to relate cut decompositions to
edge colorings of planar multigraphs.
We include a short proof to make explicit the affine
isomorphism used in Section~\ref{subsec:markov-width}.

\begin{lemma}\label{lem:planar-dual}
Let \(H\) be a connected plane graph with a perfect matching
and simple plane dual \(H^*\).
Then \(\Pc_H\) is unimodularly equivalent to a face of
\(\operatorname{Cut}(H^*)\).
\end{lemma}

\begin{proof}
Identify each edge of \(H\) with its dual edge and fix a
perfect matching \(M_0\) of \(H\).
The affine involution \(\psi_{M_0}\) that replaces \(x_e\) by
\(1-x_e\) for \(e\in M_0\) and fixes all other coordinates is
unimodular. On edge sets it takes symmetric difference with \(M_0\).

By plane duality the cuts of \(H^*\) are exactly the edge sets
of \(H\) of even degree at every vertex. Taking symmetric
difference with \(M_0\) makes all these degrees odd, and conversely.
Such an edge set has at least \(|V(H)|/2\) edges, with equality
precisely for a perfect matching. Thus minimizing the sum of the
coordinates on \(\psi_{M_0}(\operatorname{Cut}(H^*))\) gives
\(\Pc_H\). Applying the involution again gives the face
\[
 \mathcal F=\psi_{M_0}(\Pc_H)
 =\operatorname{conv}\{\rho(M\triangle M_0):
                  M\text{ is a perfect matching of }H\}
 \quad\text{of }\operatorname{Cut}(H^*).\qedhere
\]
\end{proof}

\begin{figure}[htbp]
\centering
\begin{tikzpicture}[line cap=round,line join=round,font=\small]
  \foreach \i in {1,...,5}{
    \coordinate (X\i) at ({90-72*(\i-1)}:2.53);
    \coordinate (Y\i) at ({90-72*(\i-1)}:1.13);
    \coordinate (Q\i) at ({126-72*(\i-1)}:1.48);
  }
  \foreach \i/\j in {1/5,2/1,3/2,4/3,5/4}{
    \draw[line width=.85pt] (X\j)--(X\i)--(Y\i)--(Y\j);
    \foreach \a in {X\j,X\i,Y\j,Y\i} \draw[line width=.42pt] (Q\i)--(\a);
  }
  \foreach \i in {1,...,5}{
    \foreach \a in {X,Y} \fill (\a\i) circle (1.75pt);
    \draw[fill=white,line width=.65pt] (Q\i) circle (2.1pt);
  }
  \node[above] at (X1) {\(F_1^v\)};
  \node[right] at (X2) {\(F_2^v\)};
  \node[below=1pt] at (Y1) {\(F_1^b\)};
  \node[left=1.8pt,yshift=-3.5pt] at (Y2) {\(F_2^b\)};
  \node[above right,inner sep=1.8pt] at (Q2) {\(Q_2\)};
\end{tikzpicture}
\caption{The dual \(H_5^*\). The open circles correspond to the
quadrilaterals of \(H_5\).}
\label{fig:prism-dual}
\end{figure}
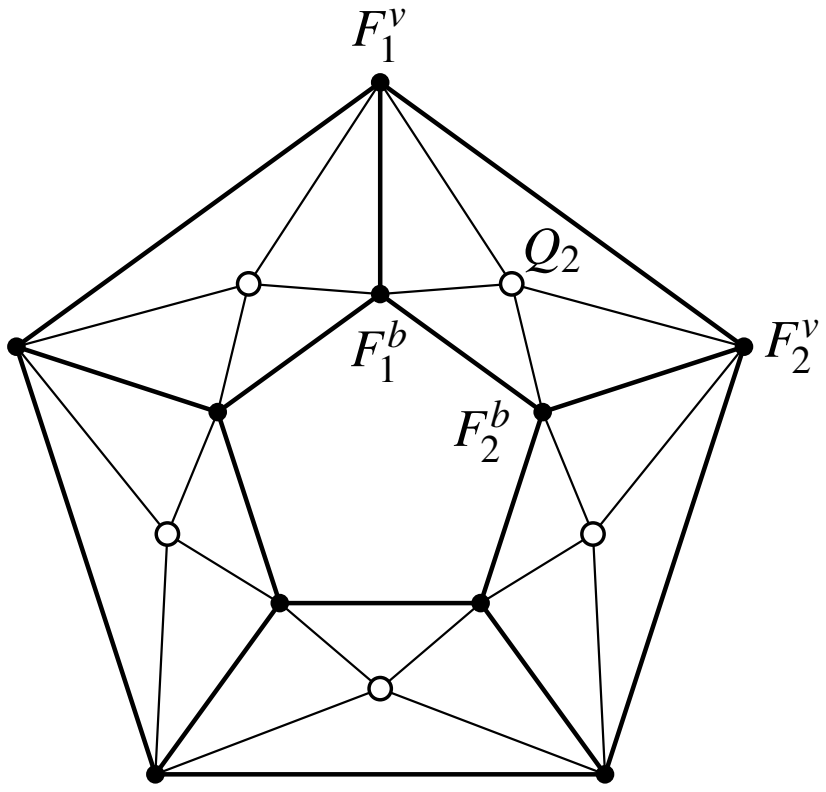

Consider the embedding of \(H_n\) in Section~\ref{sec:planar-perfect}.
Besides the \(n\) quadrilaterals \(Q_i\), its faces are the
\(2n\) pentagons
\[
 F_i^v=vU_iR_iL_{i+1}U_{i+1}v,\qquad
 F_i^b=bD_iR_iL_{i+1}D_{i+1}b.
\]
For each edge \(e\) of \(H_n\), let \(e^*\) denote
the corresponding edge of \(H_n^*\).
Then
\[
p_i^*=F_{i-1}^vF_i^v,\qquad
t_i^*=F_{i-1}^bF_i^b,\qquad
a_i^*=F_i^vF_i^b.
\]
These edges form the graph of an \(n\)-gonal prism.
Each remaining dual vertex \(Q_i\)
is adjacent to the four corners \(F_{i-1}^v,F_i^v,F_i^b,F_{i-1}^b\) of
the corresponding lateral face. Thus \(H_n^*\) is simple and
planar, with \(3n\) vertices and \(7n\) edges
(see Figure~\ref{fig:prism-dual}).

\begin{proof}[Proof of Theorem~\ref{thm:planar-cuts}]
By Theorem~\ref{thm:planar-perfect} and
Lemmas~\ref{lem:planar-dual} and~\ref{lem:face-generators},
the cut ideal of \(H_n^*\) has a minimal generator of degree \(n\).

For \(n>5\), we obtain \(H_{n-1}^*\) from \(H_n^*\)
by edge contractions.
First contract the two edges \(p_n^*\) and \(t_n^*\)
along the upper and lower rims, respectively.
Let \(A\) and \(B\) denote the resulting upper and lower
vertices, respectively.
There are now two edges between each pair of the three
vertices \(A,B,Q_n\).
Contracting one of the two edges joining \(Q_n\) to \(A\)
creates a loop and leaves four parallel edges between
\(A\) and \(B\).
Deleting the loop and keeping only one of these four edges
gives \(H_{n-1}^*\).

For each contraction the smaller cut polytope is a face of the
larger one, up to the insertion of zero and repeated coordinates
\cite[Lemma~3.2(2)]{SturmfelsSullivant2008}
(see also \cite{RomerSaeediMadani2018}). Indeed, setting the
contracted edge coordinate to zero puts its endpoints on the same
side of every cut in the face. Repeating this step and applying
Lemma~\ref{lem:face-generators} gives every degree \(5\leq k\leq n\).
\end{proof}

In particular, the graph \(H_5^*\) in Figure~\ref{fig:prism-dual}
has \(15\) vertices and its cut ideal requires a quintic.
Since it is planar, it has no \(K_5\) minor. This refutes
\cite[Conjecture~3.6]{SturmfelsSullivant2008}.

A \emph{cycle} of a binary matroid \(M\) is a possibly empty disjoint
union of circuits. The \emph{cycle ideal} of \(M\) is the toric ideal
of the convex hull of the incidence vectors of its cycles.
For a graph \(G\), write \(M(G)\) for its cycle matroid.
Let \(M\) be a connected binary matroid that is simple or cosimple.
Suppose that no sequence of deletions, series contractions, and coloop
contractions of \(M\) yields a matroid isomorphic to \(M(K_5)^*\).
R\"omer and Saeedi Madani~\cite[Lemma~7.7 and Conjecture~7.8]{RomerSaeediMadani2024}
conjectured that under these hypotheses the cycle ideal of \(M\) is
generated in degrees at most five. The following corollary refutes
the implication \(\mathrm{(c)}\Rightarrow\mathrm{(a)}\) in their conjecture.

\begin{Corollary}\label{cor:matroid-cycles}
For every \(n\geq 6\), the binary matroid \(M_n=M(H_n^*)^*\) is
connected, simple, and cosimple. It has no minor isomorphic to \(M(K_5)^*\).
Its cycle ideal has a minimal generator of degree \(k\) for
every \(5\leq k\leq n\).
\end{Corollary}

\begin{proof}
The graph \(H_n^*\) is \(2\)-connected since the prism is \(2\)-connected
and each additional vertex \(Q_i\) has four neighbors in the prism.
Thus \(M(H_n^*)\) and its dual \(M_n\) are connected.
By planar duality, \(M_n\cong M(H_n)\).
Since \(H_n\) and \(H_n^*\) are simple, \(M_n\) is both simple and
cosimple. As a graphic matroid, \(M_n\) is binary and, by Tutte's
theorem~\cite[Theorem~6.6.7(i)]{Oxley2011}, has no \(M(K_5)^*\) minor.
Finally, the cycles of \(M_n\) are precisely the cuts of \(H_n^*\),
so its cycle ideal is \(I_{\operatorname{Cut}(H_n^*)}\)
(see \cite[Examples~3.2(2) and~4.1(2)]{RomerSaeediMadani2024}).
The assertion on degrees follows from Theorem~\ref{thm:planar-cuts}.
\end{proof}

\subsection{Markov width of planar graphs}\label{subsec:markov-width}

For a graph \(G\) without isolated vertices, the \emph{binary graph
model} has a variable \(x_s\) for each \(s\in\{0,1\}^{V(G)}\).
Order the endpoints of each edge. The column corresponding to
\(s\) is
\[
 A_G(s)=(\mathbf e_{s_us_v})_{uv\in E(G)},
\]
where \(\mathbf e_{ab}\) is the unit vector indexed by
\(ab\in\{00,01,10,11\}\).
The columns are distinct \(0/1\)-vectors and hence are all the
lattice points of their convex hull.
Its toric ideal \(J_G\) records equality of the
\emph{edge margins}, the counts of the four patterns on each edge.
Thus \(\mu(G)=\omega(J_G)\).

Each state \(s\) determines the cut vector
\(c(s)=\rho(\delta_G(\{u:s_u=1\}))\).
On each edge, adding the \(01\) and \(10\) entries of the margin
gives the number of factors cutting that edge. Thus equal edge
margins imply equal sums of cut vectors. We also need a way to
go in the other direction.

\begin{proof}[Proof of Theorem~\ref{thm:markov-width}]
Set \(G=H_n^*\). Fix a perfect matching \(M_0\) of \(H_n\) and use
the face \(\mathcal F\) of \(\operatorname{Cut}(G)\) from
Lemma~\ref{lem:planar-dual}.

For each perfect matching \(M\) of \(H_n\), choose a state \(s\)
with \(c(s)=\rho(M\triangle M_0)\). Replace \(z_M\) by
\(x_s x_{\bar s}\), where \(\bar s=\mathbf 1-s\).
The two states give the same cut. On an edge \(e\), their combined
margin depends only on whether the cut contains \(e\).
\[
\begin{array}{c|cccc}
 &00&01&10&11\\ \hline
 c(s)_e=0 &1&0&0&1\\
 c(s)_e=1 &0&1&1&0
\end{array}
\]
Apply this substitution to the products \(P,N\) in
\eqref{eq:planar-lift}. Their matching vectors have equal sums.
Reflecting the same coordinates in each factor therefore gives
equal sums of cut vectors. By the table, the resulting products
\(\widehat P,\widehat N\) have equal edge margins. Hence
\(\widehat P-\widehat N\in J_G\).

Define a ring homomorphism on the state variables by
\[
 \theta(x_s)=
 \begin{cases}
 z_{M_s} &\text{if }c(s)\in\mathcal F,\quad
           \rho(M_s)=\psi_{M_0}(c(s)),\\
 0       &\text{if }c(s)\notin\mathcal F.
 \end{cases}
\]
We claim that \(\theta(J_G)\subseteq I_n\).
For any binomial in \(J_G\), the two terms have the same average
cut vector. If all factors on one side lie over \(\mathcal F\),
then the average lies in this face, so all factors on the other
side do as well. Applying the affine involution \(\psi_{M_0}\)
gives equal sums of matching vectors. In the remaining case both
terms map to zero. This proves the claim.

By \eqref{eq:planar-projection}, the composition
\(\varphi\circ\theta\) sends every homogeneous element
of \(J_G\) of degree less than \(n\) to zero.
Yet each complementary pair maps under \(\theta\) to \(z_M^2\), so
\[
 (\varphi\circ\theta)(\widehat P-\widehat N)
   =\varphi(P^2-N^2)=U^2-V^2\ne0 .
\]
Thus \(J_G\) cannot be generated in degrees below \(n\), and
\(\mu(G)\geq n\). 

Finally, we show $\operatorname{tw}(H_n^*)=5$.
Recall that eliminating a vertex completes its neighborhood to a
clique and then deletes the vertex. 
Treewidth is the minimum, over
all elimination orders, of the maximum degree at elimination
\cite{BodlaenderKoster2010}.

Initially every prism vertex has degree five. Until the first
prism vertex is eliminated, the only possible eliminations are of
vertices \(Q_i\). Each adds the two diagonals of a lateral face,
so each of its four corners loses one neighbor and gains one.
Diagonals from different faces are distinct. The first prism
vertex eliminated therefore still has degree five.

Conversely, eliminate all \(Q_i\) first, each at degree four.
The graph now consists of cyclically ordered pairs
\(S_i=\{F_i^v,F_i^b\}\), with each pair joined internally and
completely to the two adjacent pairs. Eliminating both vertices
of \(S_1\), at degrees five and four, joins \(S_n\) completely
to \(S_2\). This leaves the same graph on one fewer pair.
Repeating until three pairs remain gives \(K_6\), so width
five suffices.
\end{proof}

In particular, \(H_7^*\) already exceeds the proposed bound of
six. Letting \(n\) grow gives unbounded Markov width at fixed
treewidth five.

\subsection{Triangulated spheres}\label{subsec:spheres}
For a simplicial complex \(\Delta\), the \emph{marginal polytope}
of its \emph{binary hierarchical model} is the convex hull of the
vectors \((\mathbf e_{s|_F})_F\) for \(s\in\{0,1\}^{V(\Delta)}\),
where \(F\) ranges over the facets of \(\Delta\) and
\(\mathbf e_{s|_F}\) is the unit vector indexed by the restriction
of \(s\) to \(F\).
Write \(J_\Delta\) for its toric ideal. 
We call \(\omega(J_\Delta)\) the Markov degree of this model.
Engstr\"om, Kahle, and Sullivant
\cite[Conjecture~5.6]{EngstromKahleSullivant2014} conjectured that
\(\omega(J_\Delta)\leq 2^{d+1}\) whenever \(\Delta\) triangulates
the \(d\)-sphere.

\begin{Corollary}\label{cor:triangulated-spheres}
For every fixed \(d\geq2\), the degrees of minimal generators of
\(J_\Delta\) are unbounded as \(\Delta\) ranges over triangulations
of the \(d\)-sphere.
\end{Corollary}

\begin{proof}
In the spherical embedding of \(H_n^*\), place a new vertex in
each face, including each triangular face, and join it to all
vertices on its boundary. Since each boundary is a simple cycle,
this gives a triangulation of the \(2\)-sphere.
After \(d-2\) simplicial suspensions we obtain a triangulation
\(\Delta_{n,d}\) of the \(d\)-sphere.
Each facet of \(\Delta_{n,d}\) meets \(V(H_n^*)\) in an edge of
\(H_n^*\), and every edge occurs in this way.
Thus \(H_n^*\), viewed as a one-dimensional simplicial complex,
is the induced subcomplex on \(V(H_n^*)\).

As observed by Sullivant~\cite[proof of Proposition~5.3]{Sullivant2006},
the marginal polytope of an induced subcomplex is isomorphic
to a face of the original marginal polytope.
Here the face is obtained by fixing all new vertices to zero.
The isomorphism is unimodular since the embedding merely repeats
coordinates and inserts zeros.
Hence Lemma~\ref{lem:face-generators} and
Theorem~\ref{thm:markov-width} give
\[
 \omega(J_{\Delta_{n,d}})\geq\mu(H_n^*)\geq n.\qedhere
\]
\end{proof}

For a concrete example, \(H_9^*\) has \(27\) vertices, \(63\) edges,
and \(38\) faces. The resulting triangulation of the \(2\)-sphere
has \(65\) vertices and Markov degree at least \(9\), exceeding
the conjectured bound of \(8\).

\subsection*{Acknowledgment}
We are grateful to Nikolay Ulyanov and Hans Raj Tiwary for sharing the counterexamples presented in Section~\ref{subsec:counterexamples} and for granting us permission to include them in this paper.
This work was supported by JSPS KAKENHI Grant Number JP24K00534.


\end{document}